\documentclass{amsart}
\usepackage[T1]{fontenc}
\usepackage[utf8]{inputenc}
\usepackage{lmodern}
\usepackage{amsmath,amssymb,amsthm,mathtools,mathrsfs}
\usepackage{microtype,enumitem,booktabs}
\usepackage{aliascnt}
\usepackage{xcolor}
\usepackage{tikz-cd}
\usepackage{comment}

\definecolor{linkblue}{RGB}{30,64,105}
\usepackage[
  colorlinks=true,
  bookmarksdepth=2,
  linkcolor=linkblue,
  citecolor=linkblue,
  urlcolor=linkblue,
]{hyperref}

\usepackage[capitalise,nameinlink,noabbrev]{cleveref}

\numberwithin{equation}{section}

\theoremstyle{plain}

\newtheorem{theorem}{Theorem}[section]
\newaliascnt{proposition}{theorem}
\newtheorem{proposition}[proposition]{Proposition}
\aliascntresetthe{proposition}
\newaliascnt{lemma}{theorem}
\newtheorem{lemma}[lemma]{Lemma}
\aliascntresetthe{lemma}
\newaliascnt{corollary}{theorem}
\newtheorem{corollary}[corollary]{Corollary}
\aliascntresetthe{corollary}

\theoremstyle{definition}
\newaliascnt{definition}{theorem}
\newtheorem{definition}[definition]{Definition}
\aliascntresetthe{definition}

\theoremstyle{remark}
\newaliascnt{remark}{theorem}
\newtheorem{remark}[remark]{Remark}
\aliascntresetthe{remark}
\newaliascnt{example}{theorem}

\aliascntresetthe{example}

\DeclareMathOperator{\IG}{IG}

\DeclareMathOperator{\QH}{QH}
\DeclareMathOperator{\QK}{QK}

\DeclareMathOperator{\Lie}{Lie}

\newcommand{\C}{{\mathbb C}}
\newcommand{\R}{{\mathbf R}}
\newcommand{\Q}{{\mathbb Q}}
\newcommand{\Z}{{\mathbb Z}}
\newcommand{\N}{{\mathbb N}}
\newcommand{\cB}{{\mathcal B}}

\newcommand{\cO}{{\mathcal O}}

\newcommand{\ev}{\operatorname{ev}}

\newcommand{\ignore}[1]{}

\newcommand{\PP}{\mathbb P}
\newcommand{\OO}{\mathcal O}

\newcommand{\Lpull}{\mathbf L}
\newcommand{\derivedtensor}{\mathbin{\overset{\mathbf L}{\otimes}}}
\newcommand{\I}{\mathcal I}

\title{Positivity in equivariant quantum $K$-theory of $G/P$}

\author{Anders~S.~Buch}
\address{Department of Mathematics, Rutgers University, 110
  Frelinghuysen Road, Piscataway, NJ 08854, USA}
\email{asbuch@math.rutgers.edu}

\author{Pierre--Emmanuel Chaput}
\address{Domaine Scientifique Victor Grignard, 239, Boulevard des
  Aiguillettes, Universit{\'e} de Lorraine, B.P.  70239,
  F-54506 Vandoeuvre-l{\`e}s-Nancy Cedex, France}
\email{pierre-emmanuel.chaput@univ-lorraine.fr}

\author{Leonardo~C.~Mihalcea}
\address{Department of Mathematics, Virginia Tech University, 460
  McBryde, Blacksburg VA 24060, USA}
\email{lmihalce@math.vt.edu}

\author{Nicolas Perrin}
\address{Laboratoire de Math\'ematiques de Versailles, UVSQ, CNRS,
  Universit\'e Paris-Saclay, 78035 Versailles, France}
\email{nicolas.perrin@uvsq.fr}

\subjclass[2020]{Primary 14N35; Secondary 19E08, 14N15, 14M15}

\keywords{Quantum $K$-theory, Gromov-Witten invariants, positivity}

\date{December 18, 2026}

\begin{document}

\begin{abstract}
We prove a positivity result for the structure constants in products of Schubert
classes in the torus-equivariant quantum $K$-theory of a generalized flag
manifold $G/P$. The proof uses a variant of the Kawamata--Viehweg vanishing
theorem applied to a divisor on a resolution of a Gromov-Witten subvariety of the Kontsevich
moduli space. This divisor is the sum of the boundary divisor that separates the
third marked point from the other two marked points and the pullback of a
hyperplane class via the third evaluation map. The key step is to show that the
resulting divisor is big and nef and that the pair consisting of the ambient
space and the support of the divisor is log canonical. By Kato's
``quantum=affine'' theorem, this result also implies a positivity theorem for
the structure constants in the Pontryagin product of Schubert classes in the
equivariant $K$-homology of the affine Grassmannian, proving a conjecture of
Kumar.
\end{abstract}

\maketitle

\markboth{A.~BUCH, P.--E.~CHAPUT, L.~MIHALCEA, AND N.~PERRIN}
{POSITIVITY IN EQUIVARIANT QUANTUM $K$-THEORY OF $G/P$}

\setcounter{tocdepth}{2}
{\hypersetup{hidelinks}
\tableofcontents
}

\section{Introduction}\label{sec:statement}

\subsection{Positivity in quantum $K$-theory}

Let $X=G/P$ be a flag variety defined by a connected semisimple complex linear
algebraic group $G$ and a parabolic subgroup $P$. The (small) quantum $K$-theory
ring $\QK(X)$ of Givental and Lee \cite{Givental2000,Lee2004} is a deformation
of the $K$-theory ring $K(X)$ of algebraic vector bundles on $X$. Its structure
constants $N^{w,d}_{u,v}$ are defined by
\[
  \OO^u\star\OO^v=\sum_{w,d\geq0}N^{w,d}_{u,v}\,q^d\OO^w,
\]
where $\OO^w=[\OO_{X^w}]$ is the class of the structure sheaf of the Schubert
variety $X^w$ and $q^d$ is a Novikov monomial, encoding an effective degree
$d\in H_2(X,\Z)$. The Schubert variety $X^w$ has codimension equal to the length
$\ell(w)$ of its indexing Weyl group element.

Let $\deg(q^d)$ denote the degree of $q^d$ in the (graded) quantum cohomology
ring $\QH(X)$. The constant $N^{w,d}_{u,v}$ is nonzero only if
\[
  \ell(w)+\deg(q^d) \geq \ell(u)+\ell(v).
\]
When equality holds, the constant $N^{w,d}_{u,v}$ is a cohomological
Gromov--Witten invariant, equal to the number of rational curves satisfying
three general Schubert conditions. In particular, it is nonnegative in this
case. More generally, it has been conjectured that the constants $N^{w,d}_{u,v}$
have signs that alternate with codimension
\cite{LenartMaeno2006,BuchMihalcea2011,BuchChaputMihalceaPerrin2018}. Our main
result proves the equivariant form of this conjecture for every flag variety
$X$.

To state this result, fix a maximal torus and a Borel subgroup $T\subset
B\subset P$, and let $\alpha_1,\ldots,\alpha_s$ be the corresponding simple
roots. Let $W^P$ denote the minimal-length representatives of $W_G/W_P$. We use
the $B^-$-stable Schubert varieties $X^w=\overline{B^-wP/P}$, and write $\OO^w$
also for their equivariant structure sheaf classes. The equivariant quantum
$K$-theory ring $\QK_T(X)$ has structure constants $N^{w,d}_{u,v}(T)\in R(T)$
given by
\begin{equation}\label{eq:product}
  \OO^u\star\OO^v
  =\sum_{w\in W^P}\sum_{d\geq0}N^{w,d}_{u,v}(T)\,q^d\OO^w.
\end{equation}
Here $R(T)$ is the representation ring of $T$, and $e^\lambda$ denotes the
character of weight $\lambda$.

\begin{theorem}\label{thm:main}
  Let $X=G/P$ be any flag variety. For $u,v,w\in W^P$ and any effective degree
  $d$, we have
  \begin{equation}\label{eq:target}
    (-1)^r\, N^{w,d}_{u,v}(T)
    \ \in \ \Z_{\geq0}[e^{-\alpha_1}-1,\ldots,e^{-\alpha_s}-1] \,,
  \end{equation}
  where we set $r = \ell(w) + \deg(q^d) - \ell(u) - \ell(v)$.
\end{theorem}

The integer $r$ can be thought of as the \emph{excess of degree} of the term
$q^d \cO^w$ in \eqref{eq:product}. Forgetting equivariance gives the alternating
signs conjecture $(-1)^r N^{w,d}_{u,v}\geq0$. For $d=0$, \cref{thm:main}
specializes to the positivity theorem of Anderson, Griffeth, and Miller
\cite{AndersonGriffethMiller2011}, which proved conjectures of Griffeth and Ram
\cite{GriffethRam2004} and Graham and Kumar \cite{GrahamKumar2008}. The
corresponding nonequivariant result was proved for Grassmannians by Buch
\cite{Buch2002} and for arbitrary flag varieties by Brion \cite{Brion2002}. The lowest-degree terms recover the positivity of equivariant quantum cohomology
proved by Mihalcea \cite{Mihalcea2006Positivity}, extending Graham's theorem for
equivariant cohomology \cite{Graham2001}.

In earlier work \cite{BCMPMinuscule}, we proved the nonequivariant alternating
signs conjecture when $X$ is a minuscule flag variety or a quadric hypersurface.
That proof uses the quantum-to-classical construction for cominuscule varieties
and compares two images of spaces of stable maps
\cite{BuchMihalcea2011,ChaputPerrin2011}. The present proof instead works on the
space of stable maps itself and does not require $X$ to be cominuscule. Other
cases established by geometric methods include certain simple curve degrees on
arbitrary flag varieties \cite{LiMihalcea2014}, incidence varieties of type A
\cite{Rosset2020,Xu2024}, and the symplectic Grassmannians $\IG(2,2n)$
\cite{BenedettiPerrinXu2024}. Positivity is also known from Pieri and Chevalley
formulas in several families
\cite{BuchMihalcea2011,BuchChaputMihalceaPerrin2018,LenartNaitoSagaki2024,KounoEtAl2024,BuchChaputPerrin2026,FanGuoLiXiong2026}.

\subsection{Strategy of proof}\label{subsec:idea}

Fix $u,v,w\in W^P$ and an effective degree $d$, and let $M=\overline
M_{0,3}(X,d)$ be the Kontsevich moduli space of three-pointed stable maps to $X$
of degree $d$ and genus zero. Write $\ev_i:M\to X$ for its evaluation maps. Let
$D_3\subset M$ be the reduced union of the boundary divisors separating the
third marked point from the first two. The quantum metric correction can be
expressed by imposing vanishing along $D_3$. More precisely, an observation of
Buch and Mihalcea \cite[Remark~5.3]{BuchMihalcea2011}, implicit in Givental's
associativity argument \cite{Givental2000}, gives (see \cref{prop:EulerM})
\[
  N^{w,d}_{u,v}
  =\chi\bigl(M,\, \I_{D_3}\cdot\ev_1^*\OO^u
                  \cdot\ev_2^*\OO^v\cdot\ev_3^*\xi_w\bigr).
\]
Here $X_w=\overline{BwP/P}$ is the $B$-stable Schubert variety of dimension
$\ell(w)$, $\partial X_w=X_w\setminus BwP/P$, and
$\xi_w=[\I_{\partial X_w/X_w}]$ is dual to $\OO^w$ for the ordinary Euler
pairing.

For general $g=(g_1,g_2)\in B\times B$, define the Gromov--Witten variety $Y = M^{u,v}_w(g)$ by
\[
  Y = \ev_1^{-1}(g_1X^u)\cap\ev_2^{-1}(g_2X^v)\cap\ev_3^{-1}(X_w).
\]
Note that when $Y$ is nonempty, it has dimension $r$. Consider the divisor
\[
  F =\bigl(( Y \cap D_3)\cup
            (Y \cap\ev_3^{-1}(\partial X_w))\bigr)_{\mathrm{red}}.
\]
We prove that
\begin{equation}\label{eq:intro-ideal}
  N^{w,d}_{u,v}=\chi(Y,\I_{F/Y}),
  \quad H^i(Y,\I_{F/Y})=0\quad\text{for }i\ne r.
\end{equation}
Consequently,
\[ (-1)^rN^{w,d}_{u,v}=\dim_\C H^r(Y,\I_{F/Y})\geq0 \/. \]
The two parts of $F$ have different origins: one comes from the quantum
metric and the other from Schubert duality.

The main geometric ingredient in the proof of \eqref{eq:intro-ideal} is a nef and big divisor with reduced support
$F$. Choose a very ample line bundle $H$ on $X$, and set
$m_H=\langle c_1(H),d\rangle$. On the locus of maps with irreducible domain,
the three markings identify the domain with $(\PP^1,0,1,\infty)$, so the
embedding defined by $H$ represents a map by a tuple of homogeneous
polynomials. This rational map extends to a morphism to the Drinfeld compactification of quasimaps to $\PP(H^0(X,H)^\vee)$:
\[
  \Phi:M\longrightarrow
  Q_{m_H}=\PP\bigl(H^0(\PP^1,\OO_{\PP^1}(m_H))
                         \otimes H^0(X,H)^\vee\bigr).
\]
The existence of this morphism yields a globally generated line bundle $\Phi^*\cO_{Q_{m_H}}(1)$. Since $\Phi$ is injective on the
irreducible-domain locus, its restriction to any integral projective subvariety meeting that locus is also big.
On the boundary, trees contracted in stabilizing the marked domain become base points. Evaluation of the polynomial tuple at $\infty$ defines an
effective Cartier divisor $\Delta_H$ satisfying
\[
  (\Delta_H)_{\mathrm{red}}=D_3,
  \qquad
  \OO_M(\Delta_H)\otimes\ev_3^*H
       \simeq\Phi^*\OO_{Q_{m_H}}(1).
\]
We use this divisor in a Kawamata--Viehweg-type vanishing theorem.

To apply this vanishing theorem, we need to replace the Schubert varieties by their Bott--Samelson resolutions and the Gromov--Witten variety $M^{u,v}_w(g)$ by a resolved incidence $\cB = \cB^{u,v}_w(g)$. Since the Bott--Samelson resolutions are
cohomologically trivial, the vanishing on $\cB$ implies
the desired vanishing. On the resolution of $X_w$
there is an ample divisor supported on its boundary that
remains ample after subtracting the pullback of $H$.
Combining this divisor with
$\Delta_H$ gives the required nef and big divisor on the resolved incidence
variety $\cB$. A form of Kawamata--Viehweg vanishing then proves
\eqref{eq:intro-ideal}.

For the equivariant statement we use the mixing spaces of Anderson,
Griffeth, and Miller \cite{AndersonGriffethMiller2011}. Put
$y_i=e^{-\alpha_i}-1$, and write the Taylor expansion
\[
  (-1)^rN^{w,d}_{u,v}(T)=\sum_{J\in\N^s}b_Jy^J.
\]
The coefficient $b_J$ is computed on an incidence variety $\mathcal B_J$
over $S = \prod_i\PP^{j_i}$. Its boundary $F_J$ includes the two boundaries
above and the pullback of a boundary from the base $S$. We prove that
\[
  b_J=\dim_\C H^{r+|J|}
                 (\mathcal B_J,\I_{F_J/\mathcal B_J})\geq0.
\]
Finally, a Laurent
polynomial in the $e^{-\alpha_i}$ whose Taylor coefficients in the $y_i$
are nonnegative has only finitely many nonzero such coefficients
(\cref{lem:polynomial}). This proves \cref{thm:main}.

\subsection{The Pontryagin product on the affine Grassmannian}
\label{subsec:pontryagin}

When $P=B$, our theorem also proves a conjecture of Kumar
\cite{KumarPontryagin2026}. Assume here that $G$ is simple and simply
connected, and let $\operatorname{Gr}_G=G(\C((t)))/G(\C[[t]])$ be its affine
Grassmannian. Write $W_{\mathrm{aff}}^0$ for the minimal representatives
of $W_{\mathrm{aff}}/W_G$. For $a\in W_{\mathrm{aff}}^0$, let $\mathcal S_a$
be the structure sheaf class of the affine Schubert variety of dimension
$\ell(a)$ in $K_0^T(\operatorname{Gr}_G)$, using the Iwahori subgroup given
by the inverse image of $B$ under evaluation at $t=0$. Define the
Pontryagin structure constants by
\[
  \mathcal S_a*\mathcal S_b=\sum_c C_{a,b}^c\,\mathcal S_c.
\]

\begin{corollary}\label{cor:pontryagin}
  For all $a,b,c\in W_{\mathrm{aff}}^0$, we have
  \[
    (-1)^{\ell(a)+\ell(b)-\ell(c)}C_{a,b}^c
      \in\N[e^{\alpha_1}-1,\ldots,e^{\alpha_s}-1].
  \]
\end{corollary}

This follows from \cref{thm:main} by the $K$-theoretic Peterson correspondence,
conjectured in \cite{LamLiMihalceaShimozono2018} and proved by Kato
\cite{Kato2025}, which establishes an algebra isomorphism between appropriate
localizations of $K_0^T(\operatorname{Gr}_G)$ and $QK_T(G/B)$. In particular,
the structure constants $C_{a,b}^c$ are equal to Schubert structure constants in
$QK_T(G/B)$. The change of the Borel subgroup in \cite{KumarPontryagin2026}
replaces the generators $e^{-\alpha_i}-1$ by $e^{\alpha_i}-1$, and the
anticanonical degree of every coroot class on $G/B$ is even. The precise
reduction is given in \cite[Proposition~7.7]{KumarPontryagin2026}. By duality,
this also proves Kumar's conjecture on the coproduct in the basis of boundary
ideal sheaves.

\subsection{Conventions and the quantum metric}\label{subsec:metric}

All schemes are over $\C$. The positive roots are the nonzero weights of
$\Lie(B)$.
Let $\rho$ be half the sum of positive roots and $\rho_P$ half the sum of
positive roots of the Levi subgroup of $P$. For an effective curve class $d$,
\begin{equation}\label{eq:cdegree}
  \deg(q^d)=\langle c_1(TX),d\rangle
          =\langle2\rho-2\rho_P,\widetilde d\rangle,
\end{equation}
where $\widetilde d$ is any lift to the coroot lattice.
Effective degrees form the semigroup freely generated by the
Schubert curve classes corresponding to simple roots outside the Levi
subgroup of $P$.

We use $K_T(X)$ for the Grothendieck ring of equivariant coherent sheaves,
with derived tensor product, and $K_0^T(V)$ for the Grothendieck group of
equivariant coherent sheaves on a possibly singular scheme $V$.
Equivariant perfect complexes act on $K_0^T(V)$. On the smooth variety $X$,
every equivariant coherent sheaf has a finite equivariant locally free
resolution. Define
\begin{equation}\label{eq:dual}
  \OO^u=[\OO_{X^u}],\quad
  \xi_w=[\I_{\partial X_w/X_w}],\quad
  g_T(a,b)=\chi_T(X,a\cdot b).
\end{equation}
The classes $\OO^u$ and $\xi_u$ are dual for $g_T$, that is, we have
$g_T(\OO^u,\xi_w)=\delta_{u,w}$.

For an effective degree $d$ and a number of markings $k$ satisfying $d>0$ or $k\geq3$, let $\overline
M_{0,k}(X,d)$ denote the coarse Kontsevich moduli scheme. The equivariant
$K$-theoretic Gromov--Witten invariants of $X$ are defined by
\[
  I_d^T(a_1,\ldots,a_k)
  =\chi_T\!\left(\overline M_{0,k}(X,d),\,
       \ev_1^*a_1\derivedtensor\cdots\derivedtensor\ev_k^*a_k\right),
\]
where $\chi_T$ is the alternating sum of the cohomology representations.
Convexity of $X$ implies that the virtual class agrees with the fundamental
class of the Kontsevich moduli space. These are the coarse-space invariants of
\cite[\S\S2, 4.1 and 5.5]{BuchMihalcea2011}. We omit the superscript $T$ when
forgetting equivariance. The quantum metric and product satisfy
\[
  G_q^T(a,b)=g_T(a,b)+\sum_{d>0}q^dI_d^T(a,b),
  \qquad
  G_q^T(a\star b,c)=\sum_{d\geq0}q^dI_d^T(a,b,c).
\]
Since the constant metric is perfect, these identities define the product
over the Novikov power series ring.

The center of $G$ acts trivially on $X$, its stable-map spaces, and their
canonical structure sheaves and boundary ideals. The coefficient formula
of \cref{prop:EulerM} therefore gives
\begin{equation}\label{eq:rootring}
  N^{w,d}_{u,v}(T)\in R(T_{\mathrm{ad}})
    =\Z[e^{\pm\alpha_1},\ldots,e^{\pm\alpha_s}],
  \qquad T_{\mathrm{ad}}=T/Z(G).
\end{equation}
For the mixing-space construction we replace $G,B,T$ by the adjoint group
and its corresponding subgroups, so that the simple roots form a basis of
the character lattice. Characters are then pulled back to the original
torus. The simply connected cover is used to describe the ordinary line
bundle $\mathcal L_\rho$ on $G/B$.

\subsection{Organization}

In \cref{sec:boundary} we recall some notation and the relation between the quantum $K$-product and the boundary divisor on the moduli space,
and in \cref{sec:big} we construct the divisor $\Delta_H$ using
the quasimap space. Sections~\ref{sec:vanishing} and~\ref{sec:BS} give the
vanishing theorem and the required facts about Bott--Samelson resolutions.
Sections~\ref{sec:ordinary-incidence} and~\ref{sec:ordinary-positivity}
establish the incidence formula and nonequivariant positivity. We introduce
the mixing spaces in \cref{sec:coeff} and construct the corresponding nef
and big divisor in \cref{sec:mixed-polarization}. Finally, \cref{sec:finish}
proves polynomiality in the simple-root variables and completes the proof
of \cref{thm:main}.

{\em Acknowledgments.} AB was partially supported by NSF grant DMS-2152316. LM
acknowledges partial support from NSF grant DMS-2152294 and would like to thank
Changzheng Li for his encouragement to complete this project. NP was partialy supported by the project FanoHK ANR-20-CE40-0023.

{\em AI disclosure.} The main proofs in this paper have both human and AI
origins. Beginning in 2023, a subset of the authors developed an initial approach to
prove positivity, based on an interpretation of structure constants as Euler
characteristics from \cite[Remark~5.3]{BuchMihalcea2011}. We learned in November
2026 about the existence of proofs of positivity results generated by AI models;
we have not seen those proofs. Subsequently, one of the authors had GPT Pro
Astra 6.2 generate an initial draft, which turned out to use a similar strategy
as the human approach. We decided to join forces and made substantial
modifications to our own AI-assisted proof, yielding the current draft. We take
full responsibility for its content.

While this paper was in the final stages of preparation, we learned about the
arXiv announcement \cite{Yang2026} of a positivity result for $QK_T(G/B)$. This
paper also uses the interpretation of structure constants as Euler
characteristics, but employs a somewhat different approach, based on stacks, to
prove the required vanishing of cohomology groups.


\section{Stable maps and the boundary \texorpdfstring{$D_3$}{D3}}\label{sec:input}\label{sec:boundary}

Fix an effective degree $d \in H_2(X)_{\ge 0}$ and write
\begin{equation}\label{E:notation:MU}
 M=\overline M_{0,3}(X,d),\qquad
 U=\{[f:C\to X]\in M:C\text{ is irreducible}\}.
\end{equation}
All these spaces are coarse moduli schemes. In fact,
$M$ is an irreducible,
rational, projective variety of pure dimension $n+\deg(q^d)$ \cite{Tho98,KP01}.
It is locally a quotient of a smooth scheme by a finite
group, therefore it is normal with rational
singularities \cite{KollarMori1998}.
The reduced inverse image of the stable-map boundary in each smooth
deformation chart is a simple normal-crossing divisor, and $U$ is
open and dense in $M$; see
\cite[Theorems~1--3 and \S6]{FultonPandharipande1997}.

By a \emph{smooth finite quotient chart} we mean an etale-local
presentation $V/\Gamma\to M$, with $V$ smooth and $\Gamma$ finite.
A finite quotient of a
smooth variety is locally $\Q$-factorial. In particular,
$M$ is $\Q$-factorial, and every Weil divisor on $M$ is $\Q$-Cartier,
thus it determines an element in $Pic(M)_\Q$; see also \Cref{rem:ideal}.

\begin{definition}\label{def:D}
The divisor $D=D_3\subset M$ is the reduced union
of the divisors whose general map has two components, with marks $1,2$
on one component and mark $3$ on the other.
By the stability condition, the degree of the mark-$3$
component is positive; the other degree may be zero. For $d=0$, set $D=0$.
Write $\I_D=\OO_{M}(-D)$ for its reduced
divisorial ideal. (Note that since $D$ is not Cartier, $\I_D$ may not be a line bundle; see also \Cref{rem:ideal}.)
\end{definition}

Buch and Mihalcea \cite[Remark~5.3]{BuchMihalcea2011} expressed
the structure constant as a difference of two Euler characteristics.
We recall the equivariant form of their identity, written using the
ideal sequence of $D_3$. See also \cite[\S4]{BCMP16}.
\begin{proposition}\label{prop:EulerM}
Let $M=\overline M_{0,3}(X,d)$ and $D=D_3$. Then
\begin{equation}\label{eq:equivEuler}
 N^{w,d}_{u,v}(T)=
 \chi_T\!\left(M,\I_D\derivedtensor\ev_1^*\OO_{X^u}
    \derivedtensor\ev_2^*\OO_{X^v}
    \derivedtensor \ev_3^*\xi_w\right).
\end{equation}
\end{proposition}
\begin{proof} This follows from the boundary inclusion--exclusion formula in
\cite[\S\S3--4]{Givental2000}; its interpretation as
$[\OO_M]-[\OO_D]$ is stated explicitly in
\cite[Remark~5.3]{BuchMihalcea2011}. Briefly,
for a splitting $\mathbf d=(d_0,\ldots,d_k)$ with
$d_0\geq0$ and $d_i>0$ for $i>0$, let
\[
 Z_{\mathbf d}=
 \overline M_{0,3}(X,d_0)\times_X
 \overline M_{0,2}(X,d_1)\times_X\cdots\times_X
 \overline M_{0,2}(X,d_k),
\]
where $\iota_{\mathbf d}:Z_{\mathbf d}\to M$ be the gluing
morphism. Then one checks that
\[
 [\I_D]=
 \sum_{k\geq0}(-1)^k
 \sum_{\substack{d_0+\cdots+d_k=d\\
                  d_0\geq0,\ d_i>0\ (i>0)}}
    (\iota_{\mathbf d})_*[\OO_{Z_{\mathbf d}}]
       \quad\text{in }K_0^T(M).
\]
(See also \S 4 and the footnote following \cite[Theorem~4.3]{BCMP16}
for the formulation for arbitrary projective homogeneous
spaces.)
The class $\xi_w$ appears because it is the Poincar{\'e} dual of the
Schubert class $\cO^w$.\end{proof}

\begin{lemma}\label{lem:Dfree}
Every component of $D$ has a dense open set of maps with trivial
automorphism group. If $q:V\to V/\Gamma$ is a smooth deformation quotient
chart and $D_V$ is its reduced correction boundary, then
\[
 q^*D=D_V
\]
as rational Cartier divisors on the chart.
\end{lemma}

\begin{proof}
On the dense two-component locus write $C=C_{12}\cup C_3$.
An automorphism fixes both markings and the node on $C_{12}$, and is
therefore the identity on that projective line. Fix the positive-degree
map on $C_3$ and its attaching point $a$, temporarily omitting mark $3$.
The group $\operatorname{Aut}(f_3,a)$ is finite. The union of the fixed
points of its nonidentity elements is a finite subset of $C_3\simeq\PP^1$.
Choosing mark $3$ outside that set and $a$ makes the whole map
automorphism-free. Its divisorial ramification index is therefore one,
which gives the stated rational divisorial pullback.
\end{proof}

\begin{remark}[Divisors and ideals must be distinguished]\label{rem:ideal}
Even $q^*D=D_V$ does not imply $q^*\I_D=\OO_V(-D_V)$.
For example, let $\{\pm1\}$ act on $\mathbb A^2$ by
$(x,y)\mapsto(-x,-y)$ and let $D$ be the image of $x=0$.
On the quotient
\[
 \C[a,b,c]/(ac-b^2),\qquad a=x^2,\quad b=xy,\quad c=y^2,
\]
the ideal of $D$ is $(a,b)$. Its extended ideal in $\C[x,y]$,
the natural image of $q^*\I_D$ in $\OO_V$, is $(x^2,xy)$,
whereas the reduced upstairs ideal is $(x)$. The sheaf pullback
itself may also have torsion. Nevertheless
$q^*D=(x=0)$ as rational divisors.
\end{remark}


\section{A nef and big divisor from the quasimap space}
\label{sec:big}
We continue using the notation $M$, $U$ and $D_3$ of \cref{sec:boundary}.
Let $H$ be a very ample line bundle on $X$. For the equivariant
argument we also choose a $G$-linearization on $H$, as provided,
for example, by the natural action on $\det TX$.
We will construct an effective Cartier divisor $\Delta_H$ on $M$
with reduced support $D_3$ such that the line bundle
\begin{equation}\label{eq:BH}
 B_H^{\mathrm{qm}}:=\OO_M(\Delta_H)\otimes\ev_3^*H
\end{equation}
is globally generated and restricts to a big line bundle on every
integral projective subvariety meeting $U$. The vanishing theorem
of \cref{sec:vanishing} allows positive multiplicities along the
components of $D_3$, while the ideal in \eqref{eq:equivEuler}
remains $\I_{D_3}$.

\subsection{The morphism to the quasimap space}

Let $V=H^0(X,H)^\vee$ and let $\iota:X\hookrightarrow\PP(V)$ be
the embedding defined by $H$, where $\PP(V)$ parametrizes lines in
$V$. Set $m_H=\langle c_1(H),d\rangle$. We use the graph space and
the quasimap space of $\PP(V)$,
\[
 G_{m_H}=\overline M_{0,0}(\PP^1\times\PP(V),(1,m_H)),\qquad
 Q_{m_H}=\PP\bigl(H^0(\PP^1,\OO_{\PP^1}(m_H))\otimes V\bigr).
\]
The morphism we need is the composition
\begin{equation}\label{eq:Phi}
 \Phi:M\xrightarrow{\ \beta\ }G_{m_H}\xrightarrow{\ \mu\ }Q_{m_H}.
\end{equation}

To define $\beta$, consider a family of stable maps
$(\mathcal C\to S,p_1,p_2,p_3,f)$ to $X$. Forgetting the map
and stabilizing the three-pointed curve gives a contraction
\[
 \kappa:\mathcal C\longrightarrow\PP^1\times S
\]
taking the markings to $0,1,\infty$, respectively.
The map $(\kappa,\iota\circ f)$ to
$\PP^1\times\PP(V)$ over $S$, followed by forgetting the markings
and stabilizing, defines a family of stable maps of bidegree $(1,m_H)$.
The construction on families commutes with base change, so it
defines a morphism of moduli stacks and hence the morphism $\beta$
on coarse moduli spaces
\cite[\S\S0.4, 1.3]{FultonPandharipande1997}.

For the morphism $\mu$, see Givental's Main Lemma
\cite[\S11]{Givental1996} and \cite[\S2.1]{GiventalLee2003}.
Recall its description on points. The unique component $C_0$
mapping isomorphically to $\PP^1$ is called the parametrized
component. By Givental's Main Lemma there is a
morphism
\[
 \mu:G_m\longrightarrow Q_m;
\]
see \cite[\S11, Main Lemma and its proof]{Givental1996}
and \cite[\S2.1]{GiventalLee2003}. More explicitly, represent the map $C_0 \to \PP^N$ by
a tuple $(f_0,\ldots,f_N)$ of degree $m_0$ with no common zeros.
If the attached trees have degrees $m_j$ and attach at
$z_j\in\PP^1$, then
\[
 \mu([f])=[g f_0:\cdots:g f_N],
 \qquad
 g=\prod_j\ell_{z_j}^{m_j},
 \qquad
 m_0+\sum_jm_j=m,
\]
where $\ell_{z_j}$ is a linear form vanishing at $z_j$.
Thus each attached tree becomes a base point whose
multiplicity is the degree of that tree.

On $U$ there are no attached trees. The three markings identify the
source uniquely with $(\PP^1,0,1,\infty)$, and the polynomial tuple
recovers the map to $X$. In particular, $\Phi|_U$ is injective.
For $d=0$ we have $M=X$, $Q_0=\PP(V)$ and $\Phi=\iota$.

\subsection{The divisor of base points at infinity}
Set $W=H^0(\PP^1,\OO_{\PP^1}(m_H))\otimes V$, so that
$Q_{m_H}=\PP(W)$. Pulling back the tautological exact sequence
on $Q_{m_H}$ by $\Phi$ gives
\[
 0\longrightarrow\Phi^*\OO_{Q_{m_H}}(-1)
 \longrightarrow W\otimes\OO_M
 \longrightarrow\Phi^*\mathcal Q
 \longrightarrow0,
\]
where $\mathcal Q$ is the tautological quotient bundle.
After trivializing $\OO_{\PP^1}(m_H)$ at $\infty$, evaluation
at $\infty$ defines a linear map $W\to V$, and hence a composite
\[
 \Phi^*\OO_{Q_{m_H}}(-1)
 \longrightarrow W\otimes\OO_M
 \xrightarrow{\ \mathrm{ev}_\infty\ } V\otimes\OO_M.
\]
On the other hand, pulling back the tautological line subbundle
on $\PP(V)$ by $\iota\circ\ev_3$ gives the line subbundle
$\ev_3^*(H^\vee)\subset V\otimes\OO_M$.
By construction of $\Phi$, over $U$ the image of the above
composite coincides with this line subbundle, since the third
marking corresponds to $\infty$. Thus the induced homomorphism
\[
 \Phi^*\OO_{Q_{m_H}}(-1)
 \longrightarrow
 (V\otimes\OO_M)/\ev_3^*(H^\vee)
\]
vanishes on $U$, and hence everywhere, since $M$ is integral
and the quotient bundle is locally free. We therefore obtain
a homomorphism of line bundles
\begin{equation}\label{eq:quasimap-evaluation}
 \epsilon_\infty:\Phi^*\OO_{Q_{m_H}}(-1)
 \longrightarrow\ev_3^*(H^\vee)
\end{equation}
which is an isomorphism over $U$. Denote its zero divisor by
$\Delta_H$. When $H$ is $G$-linearized, $G$ acts on $V$ and
trivially on $\PP^1$. The formula for $\mu$ commutes with the
action on $V$, as does evaluation at $\infty$. Thus $\Phi$ and
$\epsilon_\infty$ are $G$-equivariant.

\begin{lemma}\label{lem:semiample}
The divisor $\Delta_H$ is an effective Cartier divisor with
$(\Delta_H)_{\mathrm{red}}=D_3$, and
\begin{equation}\label{eq:quasimap-pullback}
 B_H^{\mathrm{qm}}\simeq\Phi^*\OO_{Q_{m_H}}(1).
\end{equation}
In particular, $B_H^{\mathrm{qm}}$ is globally generated and
hence nef. If $H$ is $G$-linearized, then $\Delta_H$ is $G$-invariant
and the isomorphism is $G$-equivariant.
\end{lemma}

\begin{proof}
The map \eqref{eq:quasimap-evaluation} is a nonzero section of
$\Phi^*\OO_{Q_{m_H}}(1)\otimes\ev_3^*(H^\vee)$ on the integral
scheme $M$. Its zero scheme is therefore an effective Cartier
divisor. Identifying the section with the canonical section of
$\OO_M(\Delta_H)$ gives \eqref{eq:quasimap-pullback}. In the
equivariant setting this identification respects the linearizations
because $\epsilon_\infty$ is invariant.

If $d=0$, the section is nowhere zero and $D_3$ is empty.
Otherwise the support of $\Delta_H$ is a union of prime divisors
in $M\setminus U$. It therefore suffices to consider a general
point of each boundary divisor. The source then has two components. The one
carrying at least two markings survives stabilization, and the
other has positive degree by stability. By the description of
$\mu$, the quasimap has a base point at $\infty$ precisely when
the latter component carries marking $3$ alone. This is exactly
the condition defining $D_3$.
\end{proof}

\begin{theorem}\label{lem:big}
Let $Z\subseteq M$ be an integral projective subvariety meeting $U$.
Then $B_H^{\mathrm{qm}}|_Z$ is big. In particular,
$B_H^{\mathrm{qm}}\cdot C>0$ for every integral complete curve
$C\subseteq M$ meeting $U$.
\end{theorem}

\begin{proof}
Since $\Phi$ is injective on the dense open subset $Z\cap U$ of $Z$,
the restriction $\Phi|_Z$ is generically finite onto its image.
Writing $r=\dim Z$, the projection formula gives
\[
 \int_Z c_1(B_H^{\mathrm{qm}}|_Z)^r
 =\deg(Z\to\Phi(Z))\deg\Phi(Z)>0.
\]
The assertion follows from the numerical criterion for bigness
of a nef line bundle \cite[Theorem~2.2.16]{Lazarsfeld2004}.
\end{proof}

\begin{remark}
The divisor $D$ itself on $M$ has a very natural interpretation and can be realized and the divisor $\psi_3$ given by the cotangent line at the third marked point. Furthermore, it can be proved using results of Coskun, Harris and Starr \cite{CoskunHarrisStarr2009} that the divisor $B’_H := \psi_3 + \ev_3^*H$ is semiample and therefore nef. Note also that the bigness of $B_H$ and $B’_H$ are equivalent. Indeed, we have
$$B_H = B’_H + \sum_{k = 1}^d(k - 1)D_{3,k}$$
Thus if $B’_H$ is big so is $B_H$ as the sum of a big and an effective divisor. Conversely, we have
$$dB’_H = B_H + \sum_{k = 1}^d(d - k)D_{3,k} + (d - 1) \ev_3^*H \/.$$
Since $\ev_3^*H$ is globally generated, it is effective and thus if $B_H$ is big, so is $B’_H$ as the sum of a big and an effective divisor. So $B'_H$ and $\psi_3$ could also be used to prove our positivity result.
Finally $B_H$ is globally generated and defines a morphism (the map $\Phi$) while $B’_H$ is only semiample: a multiple of $B’_H$ is globally generated.
\end{remark}

\begin{remark}
The divisor $D=D_3$ admits a natural interpretation in terms of
cotangent line classes. Indeed, in $\operatorname{Pic}(M)_{\Q}$,
we have
$[D]=\psi_3$,
where $\psi_3$ is the first Chern class of the cotangent line bundle
at the third marked point. This follows from the comparison formula
for cotangent line classes under stabilization to
$\overline M_{0,3}$, which is a point; see
\cite[\S2.1]{GraberKockPandharipande2002}.

Furthermore, by applying the results of Coskun, Harris and Starr
\cite[Theorem~2.3 and Proposition~2.5]{CoskunHarrisStarr2009}
to the embedding $X\hookrightarrow\PP(V)$ induced by $H$, one can
show that the divisor
\[
  B'_H:=\psi_3+\ev_3^*H
\]
is semiample, hence nef.
The divisors $B_H^{\mathrm{qm}}$ and $B'_H$ are big simultaneously.
Indeed, assume that $d\ne 0$ and set
$k_\delta=\langle c_1(H),\delta\rangle$.
By the multiplicity formula in the preceding remark, we have
\[
 B_H^{\mathrm{qm}}
 = B'_H+\sum_{0<\delta\le d}(k_\delta-1)D_{3,\delta}.
\]
Conversely,
\[
 m_H B'_H
 = B_H^{\mathrm{qm}}
   +\sum_{0<\delta\le d}(m_H-k_\delta)D_{3,\delta}
   +(m_H-1)\ev_3^*H.
\]
Since $1\le k_\delta\le m_H$ and $\ev_3^*H$ is globally
generated, both assertions follow from the fact that the sum of
a big divisor and an effective divisor is big. The same argument
applies after restriction to any integral projective subvariety
of $M$ meeting $U$. For $d=0$, the two divisors coincide.

Consequently, one could equally well use $\psi_3$ and $B'_H$
in the proof of positivity below. The advantage of the quasimap
construction is that $B_H^{\mathrm{qm}}$ is globally generated
and comes equipped with an explicit morphism $\Phi$ satisfying
\[
  B_H^{\mathrm{qm}}=\Phi^*\OO_{Q_{m_H}}(1).
\]
\end{remark}

\section{A variant of the Kawamata--Viehweg vanishing theorem}\label{sec:vanishing}
In this section we prove the key vanishing theorem needed for the proof of positivity of QK structure constants.
The statement generalizes the usual Kawamata--Viehweg
theorem which was long used in Schubert calculus to prove positivity statements \cite{Brion2002, AndersonGriffethMiller2011}. We start by recalling the relevant definitions, following \cite{KollarMori1998,Kollar2013}.

\begin{definition}[Log discrepancies and singularities of pairs]
\label{def:klt-lc}
Let $V$ be a normal complex variety, and let $\Delta$ be an
effective $\mathbb Q$-Weil divisor such that $K_V+\Delta$ is
$\mathbb Q$-Cartier.

A \emph{prime divisor over $V$} is a prime divisor
$E\subset \widetilde V$ on a smooth variety $\widetilde V$ admitting a
proper birational morphism $f:\widetilde V\to V$.
Choose compatible canonical divisors $K_{\widetilde V}$ and $K_V$,
so that $f_*K_{\widetilde V}=K_V$. (This is possible by defining $K_{\widetilde V}$ using the pull back of a differential form defining $K_V$.)
The \emph{log discrepancy} of $E$ with respect to $(V,\Delta)$ is
\[
  A_{V,\Delta}(E)
  =
  1+\operatorname{coeff}_E
    \bigl(K_{\widetilde V}-f^*(K_V+\Delta)\bigr).
\]
This number is independent of the chosen birational model
and of the compatible choice of canonical divisors.

The pair $(V,\Delta)$ is \emph{Kawamata log terminal}
(abbreviated \emph{klt}) if
\[
  A_{V,\Delta}(E)>0
  \qquad\text{for every prime divisor $E$ over $V$}.
\]
It is \emph{log canonical} (abbreviated \emph{lc}) if
\[
  A_{V,\Delta}(E)\geq 0
  \qquad\text{for every prime divisor $E$ over $V$}.
\]

A normal variety $V$ has \emph{klt singularities} if
$K_V$ is $\mathbb Q$-Cartier and the pair $(V,0)$ is klt.
See e.g.
\cite[Definition~2.34]{KollarMori1998}.
\end{definition}

\begin{remark}[Discrepancy conventions and a resolution criterion]
\label{rem:discrepancy-conventions}
Every prime divisor \(E\ \subset V\) is also regarded as a prime divisor over \(V\), by identifying it with its strict transform on the resolution $f: \widetilde V \to V$. For such a divisor $E$, one has
\[
  A_{V,\Delta}(E)=1-\operatorname{coeff}_E(\Delta).
\]
The ordinary discrepancy is
$a(E;V,\Delta)=A_{V,\Delta}(E)-1$.
Thus klt means $a(E;V,\Delta)>-1$ for every $E$, while
log canonical means $a(E;V,\Delta)\geq-1$ for every $E$.

Equivalently, choose a log resolution $f:\widetilde V\to V$, so
$\widetilde V$ is smooth, and the union of the exceptional locus with
the strict transform of $\operatorname{Supp}(\Delta)$
is a simple normal-crossing divisor. Define $\Delta_{\widetilde V}$ by
\[
  K_{\widetilde V}+\Delta_{\widetilde V}=f^*(K_V+\Delta).
\]
Then $(V,\Delta)$ is klt (respectively, log canonical)
if and only if every coefficient of $\Delta_{\widetilde V}$ is strictly
less than one (respectively, at most one).
The divisor $\Delta_{\widetilde V}$ is allowed to have negative coefficients.
See \cite[Corollary~2.31 and Definition~2.34]{KollarMori1998}.
\end{remark}

Variants of the following consequence of the Kawamata--Viehweg vanishing theorem appeared in the literature;
see \cite[Theorem~2.70]{KollarMori1998},
\cite[Theorem~1.1]{Fujino2024}, and
\cite[Lemma~4 and its proof]{Brion2002}.
Since we could not locate this precise formulation,
we include a proof.
\begin{proposition}\label{lem:mixed-boundary-vanishing}

Let $V$ be a normal projective variety with klt singularities. Let
\[
  F=\sum_{j=1}^k F_j
\]
be a reduced effective $\mathbb Q$-Cartier Weil divisor such that
$(V,F)$ is log canonical. Suppose that
\[
  A=\sum_{j=1}^k a_jF_j,\qquad a_j\in\mathbb Q_{>0},
\]
is a nef and big $\mathbb Q$-Cartier $\mathbb Q$-divisor. Then
\begin{equation}\label{eq:coarseVanishing}
  H^i(V,\mathcal I_F)
  =H^i(V,\mathcal O_V(-F))=0
  \qquad\text{for }0\leq i<\dim V.
\end{equation}
\end{proposition}

\begin{proof} Let $s=\dim V$.
If $s=0$, there is nothing to prove. Assume $s>0$.
Since $A$ is big, it is nonzero, and hence $k>0$.
Choose a positive rational number $\varepsilon$ such that
$\varepsilon a_j<1$ for every $j$, and set
\[
  \Delta=F-\varepsilon A
        =\sum_{j=1}^k(1-\varepsilon a_j)F_j.
\]
Thus $\Delta$ is an effective $\mathbb Q$-Cartier $\mathbb Q$-divisor.
Since $V$ is klt, $K_V$ is $\mathbb Q$-Cartier, so
$K_V+\Delta$ is also $\mathbb Q$-Cartier.
We first check that $(V,\Delta)$ is klt.

Put $t=\varepsilon\min_j a_j$.
Then $0<t<1$ and $\Delta\leq(1-t)F$.
Let $E$ be a prime divisor over $V$. We calculate the log discrepancy
$A_{V, \Delta}(E)$ using linearity in the boundary. Observe first that
\[
  A_{V,(1-t)F}(E)
  =
  t\,A_{V,0}(E)+(1-t)\,A_{V,F}(E)>0,
\]
because $(V,0)$ is klt and $(V,F)$ is log canonical.
Moreover, $(1-t)F-\Delta$ is effective and $\mathbb Q$-Cartier,
so
\[
  A_{V,\Delta}(E)
  =
  A_{V,(1-t)F}(E)
  +\operatorname{ord}_E\bigl((1-t)F-\Delta\bigr)>0.
\]
This holds for every prime divisor $E$ over $V$,
therefore $(V,\Delta)$ is klt.

The general Kodaira vanishing theorem
\cite[Theorem~2.70]{KollarMori1998}, with the explicit proof
given in \cite[Theorem~1.1]{Fujino2024}, states that if
$(V,\Delta)$ is a proper klt pair and $N$ is an integral
$\mathbb Q$-Cartier Weil divisor satisfying
\[
  N\equiv M+\Delta
\]
for a nef and big $\mathbb Q$-Cartier $\mathbb Q$-divisor $M$,
then
\[
  H^i(V,\mathcal O_V(-N))=0
  \qquad\text{for }i<\dim V.
\]
Apply this theorem with $N=F$ and $M=\varepsilon A$,
using the equality $F=\varepsilon A+\Delta$.

Finally, normality of $V$ identifies $\mathcal O_V(-F)$
with the ideal of the reduced union of the prime divisors $F_j$:
a regular function belongs to this divisorial sheaf precisely
when it vanishes along every $F_j$.
Thus $\mathcal O_V(-F)=\mathcal I_F$, which proves the claim.
\end{proof}
\begin{corollary}
\label{cor:mixed-top-cohomology}
Let $V$ be a nonempty normal projective scheme of pure
dimension $s$, and let $F$ be a reduced effective Weil divisor
on $V$. Assume that each irreducible component of $V$,
together with the restriction of $F$, satisfies the
hypotheses of Proposition~\ref{lem:mixed-boundary-vanishing}.
Then
\[
 H^i(V,\mathcal O_V(-F))=0
 \qquad(0\leq i<s),
\]
and
\[
 \chi(V,\mathcal O_V(-F))
   =(-1)^s\dim_{\mathbb C}H^s(V,\mathcal O_V(-F)).
\]
\end{corollary}

\begin{proof}
Since $V$ is normal, its irreducible components are disjoint.
Applying Proposition~\ref{lem:mixed-boundary-vanishing}
componentwise gives the required vanishing for $i<s$.
Moreover, cohomology of coherent sheaves vanishes in degrees greater
than $s$, since $\dim V=s$. The equality for the Euler characteristic follows.
\end{proof}


\section{Bott--Samelson resolutions and boundary ideals}
\label{sec:BS}
We need to replace the three Schubert
varieties by their Bott-Samelson resolutions. 
We recall some of their properties, including 
cohomological triviality of the resolution morphism, 
following e.g., \cite[Sections~2.2 and~3.4]{BrionKumar2005}.

For each simple reflection $s_i\in W_G$, let $P_i$ be the
minimal parabolic subgroup containing $Bs_i B$. For $w\in W^P$, fix
a reduced expression $w=s_{i_1}\cdots s_{i_\ell}$ and set
\[
 Z_w=P_{i_1}\times^B P_{i_2}\times^B
       \cdots\times^B P_{i_\ell}/B.
\]
Explicitly, this is the quotient of
$P_{i_1}\times\cdots\times P_{i_\ell}$ by the right action
\[
 (p_1,\ldots,p_\ell)\cdot(b_1,\ldots,b_\ell)
 =(p_1b_1,b_1^{-1}p_2b_2,\ldots,b_{\ell-1}^{-1}p_\ell b_\ell).
\]
Multiplication defines the $B$-equivariant morphism
\[
 \tau_w:Z_w\longrightarrow X_w,\qquad
 [p_1,\ldots,p_\ell]\longmapsto p_1\cdots p_\ell P/P.
\]
The variety $Z_w$ is a smooth projective iterated $\PP^1$-bundle.
Because $w$ is the minimal representative of its coset,
$\tau_w$ is birational and is an isomorphism over $BwP/P$.
For $\ell=0$, $Z_w$ is a point. Define the standard divisors $E_j := \{[p_1,\cdots,p_\ell] \in Z_w \ | \ p_j \in B\}$,
and
\[
 E=\partial Z_w=\sum_{j=1}^{\ell}E_j
\]
is a reduced simple normal-crossing divisor. Moreover,
$\tau_w^{-1}(\partial X_w)_{\mathrm{red}}=E$.
Each intersection of standard boundary divisors is smooth
and $B$-stable, with the corresponding subword description.

\begin{lemma}\label{lem:BS}
Let $w\in W^P$, and write
\[
 Z_w\xrightarrow{\psi}\widetilde X_w
       \xrightarrow{\eta}X_w,\qquad \tau_w=\eta\circ\psi,
\]
where $\widetilde X_w\subset G/B$ is the Schubert variety
indexed by the same minimal representative $w$.
Then
\begin{enumerate}[label=\textup{(\roman*)}]
\item
$\tau_{w*}\OO_{Z_w}=\OO_{X_w}$ and
$R^i\tau_{w*}\OO_{Z_w}=0$ for $i>0$.
\item
For the full reduced boundary $E$,
\begin{equation}\label{eq:BSboundary}
 \tau_{w*}\OO_{Z_w}(-E)=\I_{\partial X_w/X_w},
 \qquad R^i\tau_{w*}\OO_{Z_w}(-E)=0\quad(i>0).
\end{equation}
These identifications respect the canonical $T$-equivariant
structures.
\item
There are positive integers $b_j$ such that
$\sum_j b_jE_j$ is ample.
\end{enumerate}
When $Z_w$ is a point, its boundary is empty and the last
assertion uses the convention that the trivial bundle on a
point is ample.
\end{lemma}

\begin{proof}
Schubert varieties are normal with rational singularities.
Since $\tau_w$ is a resolution, this proves (i); see
\cite[Theorem~3.4.3]{BrionKumar2005}.

For (ii), the canonical-bundle formula on the
Bott--Samelson variety gives an ordinary line-bundle isomorphism
\[
 \OO_{Z_w}(-E)
   \simeq \omega_{Z_w}\otimes\psi^*\mathcal L_\rho,
\]
where $\mathcal L_\rho$ is the ample line bundle of weight
$\rho$ on $G/B$, restricted to $\widetilde X_w$.
This ordinary bundle may be described using the simply
connected cover; no $G$-linearization of $\mathcal L_\rho$
for the adjoint group is required.
The class $\psi^*\mathcal L_\rho$ is nef and big.
Relative Kawamata--Viehweg vanishing for $\tau_w$ therefore
gives the higher-direct-image vanishing in (ii).
This is precisely the boundary-vanishing argument in
\cite[proof of Lemma~4]{Brion2002}; the canonical-bundle
formula is also \cite[Proposition~2.2.2]{BrionKumar2005}.
Under (i), a regular function downstairs belongs to
$\tau_{w*}\OO_{Z_w}(-E)$ exactly when it vanishes on
$\partial X_w$. This proves the zeroth-direct-image identity.
It is induced by the natural inclusion of ideals, and is
therefore $T$-equivariant, even though the preceding
canonical-bundle calculation was used only nonequivariantly.

Assertion (iii) is \cite[Exercise~3.1.E.3(f)]{BrionKumar2005};
see also \cite[proof of Lemma~4]{Brion2002}.
\end{proof}

For $u\in W^P$, we likewise choose a $B^-$-equivariant
opposite Bott--Samelson resolution
$\tau^u:Z^u\to X^u$.
It has dimension $n-\ell(u)$, is an isomorphism over
$B^-uP/P$, and satisfies the analogous structure-sheaf
pushforward statement. Its standard boundary intersections
are smooth and $B^-$-stable. We will use
$\tau_1=\tau^u$, $\tau_2=\tau^v$, and $\tau_3=\tau_w$.


\section{Fibre products and transversality properties}
\label{sec:ordinary-incidence}
The goal of this section is to define the main object needed in the proof of
positivity, a certain fibre product ${\mathcal B}_{w}^{u,v}(g)$ of the moduli
space of stable maps to $X$ and a triple product $Z^u \times Z^v \times Z_w$ of
Bott-Samelson varieties, equipped with a divisor which will be used for the
vanishing theorem. We need to prove a number of properties, culminating in
\Cref{prop:ordinary-euler-ideal} where the QK Schubert structure constants are
realized as an Euler characteristic of a divisorial sheaf on the incidence
variety ${\mathcal B}_{w}^{u,v}(g)$.

\subsection{The triple incidence}

Recall the notation $M=\overline M_{0,3}(X,d)$, its correction boundary
$D=D_3$, and the irreducible-domain locus $U\subset M$.
Throughout this section $g=(g_1,g_2)$ belongs to $B^2=B\times B$.
Set $X^3=X\times X\times X$ and define
\[
 Z^{u,v}=Z^u\times Z^v,\qquad
 \mathcal Z^{u,v}_w=Z^u\times Z^v\times Z_w,\qquad
 e=(\ev_1,\ev_2,\ev_3):M\longrightarrow X^3.
\]
Let $\tau_1:Z^u\to X$, $\tau_2:Z^v\to X$, and
$\tau_3:Z_w\to X$ be the Bott--Samelson maps, and write
\begin{equation}\label{E:def-tau_g}
 \tau_g:\mathcal Z^{u,v}_w\longrightarrow X^3,\qquad
 (z_1,z_2,z_3)\longmapsto
 (g_1\tau_1(z_1),g_2\tau_2(z_2),\tau_3(z_3)).
\end{equation}
Define the triple incidence scheme $\mathcal B^{u,v}_w(g)$ as the fiber product
\[
 \mathcal B^{u,v}_w(g)
 :=M\times_{X^3,\,e,\,\tau_g}\mathcal Z^{u,v}_w.
\]
Thus the defining square is Cartesian:
\begin{equation}\label{eq:ordinary-incidence-definition}
\begin{tikzcd}[column sep=large,row sep=large]
 \mathcal B^{u,v}_w(g) \arrow[r,"a"] \arrow[d,"p"']
 & \mathcal Z^{u,v}_w \arrow[d,"\tau_g"] \\
 M \arrow[r,"e"'] & X^3.
\end{tikzcd}
\end{equation}
Set $\mathcal B^{u,v}_w=\mathcal B^{u,v}_w(1,1)$.
We abbreviate $\mathcal B=\mathcal B^{u,v}_w(g)$ when $u,v,w,d,g$
are fixed and put $a_i=\operatorname{pr}_i\circ a$.
Let $E_3=\partial Z_w$ be the full reduced Bott--Samelson boundary and
put $\mathcal E=Z^{u,v}\times E_3\subset\mathcal Z^{u,v}_w$.
Define the divisors $D_{\mathcal B}$ and $E_{\mathcal B}$ by the
Cartesian squares
\[
\begin{tikzcd}[column sep=large,row sep=large]
 D_{\mathcal B} \arrow[r,hook] \arrow[d]
 & \mathcal B \arrow[d,"p"] \\
 D \arrow[r,hook]
 & M
\end{tikzcd}
\qquad
\begin{tikzcd}[column sep=large,row sep=large]
 E_{\mathcal B} \arrow[r,hook] \arrow[d]
 & \mathcal B \arrow[d,"a"] \\
 \mathcal E \arrow[r,hook]
 & \mathcal Z^{u,v}_w.
\end{tikzcd}
\]
Then (scheme-theoretically) $D_{\mathcal B}=p^{-1}(D)$ and
$E_{\mathcal B}=a^{-1}(\mathcal E)=a_3^{-1}(E_3)$. Set
\begin{equation}\label{eq:ordinary-boundary}
F(g)=D_{\mathcal B}\cup E_{\mathcal B}.
\end{equation}
Define
\begin{equation}\label{eq:ordinary-unresolved-definition}
 M_w^{u,v}(g)=
 \ev_1^{-1}(g_1X^u)\cap\ev_2^{-1}(g_2X^v)
                    \cap\ev_3^{-1}(X_w)\subset M,
\end{equation}
with its scheme-theoretic intersection structure.
The projection $p$ factors through a proper surjection
$\mathcal B^{u,v}_w(g)\to M_w^{u,v}(g)$.

We record two facts used to prove transversality while keeping the
third condition fixed.

\begin{lemma}\label{lem:equivariant-local-triviality}
Let $V$ be a $G$-scheme of finite type over $\C$, let
$f:V\to X=G/P$ be equivariant, and let $C\subset V$ be a
$G$-invariant closed subscheme. For every $x\in X$, there is a
Zariski-open neighborhood $S\subset X$ and isomorphisms:
\[ f^{-1}(S) \simeq S\times V_x \/; \qquad C\cap f^{-1}(S) \simeq S\times C_x \/\]
over $S$, where the subscripts denote scheme-theoretic fibers.
In particular, $\OO_V$, $\OO_C$, and $\I_{C/V}$ are flat over $X$.
This applies to $(V,C)=(M,D)$ and $f=\ev_3$.
\end{lemma}

\begin{proof}
The quotient $G\to G/P$ has Zariski-local sections: one may use the
opposite big cell and its translates. Choose $s:S\to G$ satisfying
$s(y)x=y$. The maps
\[
 (y,v)\longmapsto s(y)v,\qquad
 v\longmapsto\bigl(f(v),s(f(v))^{-1}v\bigr)
\]
are inverse isomorphisms and preserve $C$.
The product descriptions give the two structure-sheaf flatness
assertions, and the ideal sequence gives the third
\cite[Tag~00HM]{Stacks2026}.
This is the equivariant local-triviality argument of
\cite[Propositions~2.2--2.3]{BuchChaputMihalceaPerrin2013}.
\end{proof}

\begin{lemma}\label{lemma:a-smooth}
The morphism
\begin{equation}\label{eq:ordinary-smooth-action}
 \alpha:B^2\times Z^{u,v}\longrightarrow X^2,\qquad
 (g,z_1,z_2)\longmapsto(g_1\tau_1(z_1),g_2\tau_2(z_2))
\end{equation}
is smooth. Its restriction to the product of $B^2$ with any intersection of
standard Bott--Samelson boundary components is also smooth.
\end{lemma}

\begin{proof}
Each opposite Bott--Samelson map is $B^-$-equivariant.
At $(1,z)\in B\times Z^u$, the image of the differential contains
the images in $T_{\tau_1(z)}X$ of both
$\operatorname{Lie}(B)$ and $\operatorname{Lie}(B^-)$.
Their sum is all of $T_{\tau_1(z)}X$, since
$\operatorname{Lie}(B)+\operatorname{Lie}(B^-)=\operatorname{Lie}(G)$.
Translation in the first factor gives surjectivity of the tangent map everywhere.
The source and target are smooth, so this proves smoothness.
Every standard boundary intersection is smooth and $B^-$-stable,
and the same argument applies to it and to the second factor.
See also \cite[Lemma~9.1]{AndersonGriffethMiller2011}.
\end{proof}

\subsection{Transversality and the boundary geometry}

Consider the universal incidence
\[
 \mathfrak B=
 M\times_{X^3}(B^2\times\mathcal Z^{u,v}_w),
 \qquad \pi:\mathfrak B\longrightarrow B^2,
\]
where the map to $X^3$ uses $\tau_g$ from \eqref{E:def-tau_g}.
Its fiber at $g$ is $\mathcal B^{u,v}_w(g)$.
Although the universal map $B^2\times\mathcal Z^{u,v}_w\to X^3$
need not be flat, there is a canonical description
\begin{equation}\label{eq:ordinary-universal-factorization}
 \mathfrak B\simeq
 (M\times_{X,\ev_3}Z_w)
       \times_{X^2}(B^2\times Z^{u,v}).
\end{equation}
Thus $\mathfrak B$ is smooth over $M\times_XZ_w$ by
Lemma~\ref{lemma:a-smooth}, and this factorization is used in the
proofs.
\begin{proposition}\label{prop:ordinary-incidence-geometry}
For all $g$ in a nonempty Zariski-open subset of $B^2$:
\begin{enumerate}[label=\textup{(\roman*)}]
\item
$\mathcal B^{u,v}_w(g)$ is either empty, or projective and normal of pure
 dimension
\[
  r = \deg(q^d)+\ell(w)-\ell(u)-\ell(v),
\]
with finite quotient singularities. In particular, the incidence is empty if $r<0$.
\item
$D_{\mathcal B}$ and $E_{\mathcal B}$ are reduced divisors, possibly
empty, with no common irreducible component. The reduced inverse
image of $F(g)$ has simple normal crossings in smooth finite
quotient charts. The divisor $E_{\mathcal B}$ is Cartier when nonempty.
\item
Every irreducible component meets the locus where the stable map
lies in $U$ and all three Bott--Samelson coordinates lie in their
open cells. On that locus $p$ is an isomorphism onto the
corresponding locally closed subset of $M_w^{u,v}(g)$.
In particular, $p$ is birational on each irreducible component
onto its image.
\end{enumerate}
\end{proposition}

\begin{proof}
Local triviality of $\ev_3$ gives
$\dim(M\times_XZ_w)=\deg(q^d)+\ell(w)$ and normality of this
scheme. We then apply parametrized Kleiman transversality
\cite[Lemma~1 and Remark~7]{Kleiman1974} to
\eqref{eq:ordinary-universal-factorization}.
The relative dimension of the smooth map
$\alpha$ is $\dim B^2-\ell(u)-\ell(v)$.
Consequently its general incidence fiber is normal and has pure
dimension $r$ whenever nonempty.

The schemes $D\times_XZ_w$, $M\times_XE_3$, and
$D\times_XE_3$ are reduced. Indeed, over a trivializing open
subset of $X$, they are products of reduced schemes over $\C$.
By \eqref{eq:ordinary-universal-factorization}, the corresponding universal incidences are smooth over these
schemes. Their general fibers over $B^2$ are therefore reduced
in characteristic zero. Apply the dimension assertion also to
their irreducible components. The first two have general fibers
of pure dimension $r-1$ when nonempty; the last has dimension
at most $r-2$. This proves reducedness and absence of common
divisorial components.
Apply the same dimension assertion to the full stable-map
boundary and all standard Bott--Samelson boundaries. Each such
locus has positive codimension, so every component meets their
common complement. The three Bott--Samelson maps are isomorphisms
over their open cells, proving \textup{(iii)}.
The section defining $E_{\mathcal B}$ vanishes on no component
of the normal incidence; hence it is a nonzerodivisor.

For the finer local assertion, use the finite quotient deformation
charts of $M$ described in Section~\ref{sec:boundary}.
On these smooth charts, evaluation at the third marking is smooth,
also on each stable-map boundary stratum: infinitesimal target
translations preserve the stratum and give all tangent directions
at the evaluated point of $X$.
Base change by $Z_w\to X$ therefore gives smooth charts whose
stable-map and third Bott--Samelson boundaries have simple normal
crossings. Pull them back by the smooth map in
\eqref{eq:ordinary-universal-factorization} and apply generic
smoothness over $B^2$ simultaneously to their boundary strata.
For the first two Bott--Samelson boundaries use the restriction
assertion in Lemma~\ref{lemma:a-smooth}.
Thus the general fibers of these charts are smooth and all boundary
intersections have their expected codimensions. Their reduced
boundary is consequently simple normal crossing.
There are finitely many charts and boundary strata, so one open
subset of parameters suffices. The finite groups act trivially on
parameters and on the Bott--Samelson coordinates. In characteristic
zero taking invariants commutes with the base changes in question,
which gives the asserted quotient charts downstairs.
\end{proof}
\begin{remark}[Finite quotient singularities]
\label{rem:finite-quotient-singularities}
A complex variety with finite quotient singularities is normal,
has rational singularities, is klt, and is locally $\Q$-factorial;
see \cite[Propositions~5.15 and~5.20]{KollarMori1998}.
In particular, its canonical divisor and every reduced Weil divisor
on it are $\Q$-Cartier.
\end{remark}

\begin{lemma}
\label{lem:incidence-klt-lc}
\label{rem:incidence-klt-lc}
For general $g\in B^2$, suppose that
$\mathcal B=\mathcal B^{u,v}_w(g)$ is nonempty.
Then $F(g)$ is $\Q$-Cartier and the pair
$(\mathcal B,F(g))$ is log canonical, componentwise.
\end{lemma}

\begin{proof}
By Proposition~\ref{prop:ordinary-incidence-geometry},
$\mathcal B$ is normal with finite quotient singularities,
and $F(g)$ is a reduced Weil divisor.
Remark~\ref{rem:finite-quotient-singularities} therefore implies
that $\mathcal B$ is klt and that $F(g)$ is $\Q$-Cartier.
In particular, $K_{\mathcal B}+F(g)$ is $\Q$-Cartier.
The log canonicity may be checked locally
on each irreducible component. Choose a smooth finite quotient chart
\[
 \rho:\widetilde V\longrightarrow V
\]
as in Proposition~\ref{prop:ordinary-incidence-geometry}.
Write $F_V=F(g)|_V$ and
\[
 \widetilde F=\bigl(\rho^{-1}(F_V)\bigr)_{\mathrm{red}}.
\]
Then the divisor $\widetilde F$ has simple normal crossings on the
smooth variety $\widetilde V$.
Recall that the ramification divisor of $\rho$ is
\[
 \operatorname{Ram}(\rho)=\sum_E(e_E-1)E,
\]
where the sum is over the prime divisors of $\widetilde V$
and $e_E$ is the ramification index of $\rho$ along $E$.
Write
\[
 \operatorname{Ram}(\rho)=R_F+R',
\]
where $R_F$ consists of the terms lying over
$\operatorname{Supp}(F_V)$ and $R'$ consists of the
remaining terms.
Since $F_V$ is reduced, we have
\[
 \rho^*F_V=\widetilde F+R_F.
\]
Consequently,
\[
 \widetilde\Delta
 =\rho^*F_V-\operatorname{Ram}(\rho)
 =\widetilde F-R'
 \leq\widetilde F.
\]
Since $\widetilde V$ is smooth and $\widetilde F$ is a
reduced simple normal-crossing divisor, the pair
$(\widetilde V,\widetilde F)$ is log canonical
\cite[Corollary~2.31(3)]{KollarMori1998}.
It follows that $(\widetilde V,\widetilde F)$ is log canonical, thus
all log discrepancies of $(\widetilde V,\widetilde\Delta)$
are at least $0$.
The finite-morphism criterion
\cite[Proposition~5.20(4)]{KollarMori1998}
therefore implies that $(V,F_V)$ is log canonical.
\end{proof}

Together, Remark~\ref{rem:finite-quotient-singularities} and
Lemma~\ref{lem:incidence-klt-lc} establish the singularity
hypotheses required by
Proposition~\ref{lem:mixed-boundary-vanishing}:
$\mathcal B$ is klt, $F(g)$ is $\Q$-Cartier, and
$(\mathcal B,F(g))$ is log canonical.
\subsection{Structure constants as Euler characteristics}
In this section we prove \Cref{prop:ordinary-euler-ideal},
which is the key result needed to prove positivity. We need to analyze
Tor-vanishing properties, to ensure that no corrections appear
beyond the expected support.

We start with the following Lemma, which is essentially
a consequence of Sierra's results \cite{Sierra2009}.
Recall the product of evaluation maps $e: M \to X^3$.
\begin{lemma}
\label{lem:generic-Tor-independence}
After restricting to a nonempty open subset of $B^2$, the following
four vanishings hold for every $i>0$:
\begin{equation}\label{eq:ordinary-four-tor-vanishings}
\begin{aligned}
 \operatorname{Tor}^{X^3}_i(\OO_M,\OO_{\mathcal Z^{u,v}_w})&=0,&
 \operatorname{Tor}^{X^3}_i(\OO_D,\OO_{\mathcal Z^{u,v}_w})&=0,\\
 \operatorname{Tor}^{X^3}_i(\OO_M,\OO_{\mathcal E})&=0,&
 \operatorname{Tor}^{X^3}_i(\OO_D,\OO_{\mathcal E})&=0.
\end{aligned}
\end{equation}
The maps from $\mathcal Z^{u,v}_w$ and $\mathcal E$ to $X^3$
are the restrictions of $\tau_g$; the Tor sheaves are on the
respective fiber products.
Consequently
\begin{equation}\label{eq:ordinary-ideal-pullback}
 \mathbf Lp^*\I_D\simeq\I_{D_{\mathcal B}},\qquad
 \I_{F(g)}\simeq
 \mathbf Lp^*\I_D\derivedtensor a^*\OO_{\mathcal Z^{u,v}_w}(-\mathcal E).
\end{equation}
In particular, the first derived pullback is concentrated in
degree zero.
\end{lemma}
\begin{proof}
We first prove the four Tor vanishings, keeping track of the
third condition separately. Fix
\[
 V\in\{M,D\},\qquad \Sigma_3\in\{Z_w,E_3\},
\]
and put
\[
 V_{\Sigma_3}
 :=V\times_{X,\ev_3}\Sigma_3.
\]
Here the morphism $\Sigma_3\to X$ is the restriction of $\tau_3$.
If either $V$ or $\Sigma_3$ is empty, the corresponding Tor
vanishing is automatic.
Write
\[
 \alpha_g:Z^{u,v}\longrightarrow X^2,\qquad
 (z_1,z_2)\longmapsto
 \bigl(g_1\tau_1(z_1),g_2\tau_2(z_2)\bigr).
\]
For each fixed $g\in B^2$, consider the diagram
\[
\begin{tikzcd}[column sep=large,row sep=large]
 V\times_{X^3}(Z^{u,v}\times\Sigma_3)
   \arrow[r]\arrow[d]
 &
 Z^{u,v}\times\Sigma_3
   \arrow[d,"\alpha_g\times\mathrm{id}_{\Sigma_3}"]
 \\
 V_{\Sigma_3}
   \arrow[r,"r_{\Sigma_3}"]\arrow[d]
 &
 X^2\times\Sigma_3
   \arrow[d,"\mathrm{id}_{X^2}\times(\tau_3|_{\Sigma_3})"]
 \\
 V
   \arrow[r,"e|_V"]
 &
 X^3.
\end{tikzcd}
\]
Both squares are Cartesian.
The middle horizontal morphism is
$r_{\Sigma_3}(v,\sigma)
   =\bigl(\ev_1(v),\ev_2(v),\sigma\bigr)$ and
the map from the upper-right corner to $X^3$ is the restriction
of $\tau_g$.

By Lemma~\ref{lem:equivariant-local-triviality}, the morphism
$\ev_3|_V:V\to X$ is flat for both choices of $V$.
Since the projection $X^3=X^2\times X\to X$ onto the third
factor is flat, flat base change for Tor gives
\[
 \operatorname{Tor}^{X^3}_i
   \bigl(\OO_V,\OO_{X^2\times\Sigma_3}\bigr)
 \simeq
 \operatorname{Tor}^{X}_i
   \bigl(\OO_V,\OO_{\Sigma_3}\bigr)
 =0
 \qquad(i>0).
\]
These are sheaves on $V_{\Sigma_3}$.
Thus the lower square is Tor independent.

Consider the family
\[
 \alpha_{\Sigma_3}
 :=\alpha\times\mathrm{id}_{\Sigma_3}:
 B^2\times Z^{u,v}\times\Sigma_3
 \longrightarrow X^2\times\Sigma_3,
\]
together with its projection to the parameter space $B^2$.
By Lemma~\ref{lemma:a-smooth}, the morphism $\alpha$ is smooth.
Consequently $\alpha_{\Sigma_3}$ is smooth, hence flat, because
it is a base change of $\alpha$.
Apply \cite[Theorem~2.2]{Sierra2009} with parameter space $B^2$,
target $X^2\times\Sigma_3$, moving family
$\alpha_{\Sigma_3}$, moving sheaf
$\OO_{B^2\times Z^{u,v}\times\Sigma_3}$, and fixed sheaf
$\OO_{V_{\Sigma_3}}$ on the scheme
$r_{\Sigma_3}:V_{\Sigma_3}\to X^2\times\Sigma_3$.
The parameter space is smooth, hence generically reduced, and
the moving sheaf is flat over the target.
Therefore, for $g$ in a dense open subset of $B^2$,
\[
 \operatorname{Tor}^{X^2\times\Sigma_3}_i
   \bigl(\OO_{V_{\Sigma_3}},
         \OO_{Z^{u,v}\times\Sigma_3}\bigr)
 =0
 \qquad(i>0),
\]
where the second sheaf is viewed over the target through
$\alpha_g\times\mathrm{id}_{\Sigma_3}$.
Thus the upper square is Tor independent for general $g$.

The Tor independence of the lower square gives the
change-of-rings identification
\[
 \operatorname{Tor}^{X^3}_i
   \bigl(\OO_V,\OO_{Z^{u,v}\times\Sigma_3}\bigr)
 \simeq
 \operatorname{Tor}^{X^2\times\Sigma_3}_i
   \bigl(\OO_{V_{\Sigma_3}},
         \OO_{Z^{u,v}\times\Sigma_3}\bigr).
\]
Indeed, locally, a flat resolution of $\OO_V$ over $\OO_{X^3}$
remains a flat resolution of $\OO_{V_{\Sigma_3}}$ after
tensoring with $\OO_{X^2\times\Sigma_3}$, by the Tor vanishing
for the lower square. Tensoring this resolution further with
$\OO_{Z^{u,v}\times\Sigma_3}$ computes both sides.
The right-hand side vanishes for $i>0$ by Sierra's theorem.

The four vanishings in
\eqref{eq:ordinary-four-tor-vanishings} follow by choosing
the intersection of the four dense open subsets of $B^2$ obtained from the choices
\[
 (V,\Sigma_3)\in
 \{M,D\}\times\{Z_w,E_3\}.
\]
Fix $g$ in this common open subset and write
$\mathcal B=\mathcal B^{u,v}_w(g)$.
The vanishings for
$(\OO_M,\OO_{\mathcal Z^{u,v}_w})$ and
$(\OO_D,\OO_{\mathcal Z^{u,v}_w})$, together with the same
change-of-rings argument, give
\[
 \operatorname{Tor}^{M}_i
   \bigl(\OO_D,\OO_{\mathcal B}\bigr)
 \simeq
 \operatorname{Tor}^{X^3}_i
   \bigl(\OO_D,\OO_{\mathcal Z^{u,v}_w}\bigr)
 =0
 \qquad(i>0).
\]
Consequently
\[
 \mathbf Lp^*\OO_D\simeq\OO_{D_{\mathcal B}}.
\]
Applying $\mathbf Lp^*$ to the ideal sequence
\[
 0\longrightarrow\I_D
 \longrightarrow\OO_M
 \longrightarrow\OO_D
 \longrightarrow0
\]
therefore yields
\[
 \mathbf Lp^*\I_D\simeq\I_{D_{\mathcal B}},
\]
concentrated in degree zero.

The divisor $\mathcal E$ is an effective Cartier divisor on
$\mathcal Z^{u,v}_w$, with ideal sequence
\[
 0\longrightarrow
 \OO_{\mathcal Z^{u,v}_w}(-\mathcal E)
 \longrightarrow
 \OO_{\mathcal Z^{u,v}_w}
 \longrightarrow
 \OO_{\mathcal E}
 \longrightarrow0.
\]
Using the four established vanishings and change of rings once
more gives
\[
 \operatorname{Tor}^{\mathcal Z^{u,v}_w}_i
   \bigl(\OO_{\mathcal B},\OO_{\mathcal E}\bigr)=0,
 \qquad
 \operatorname{Tor}^{\mathcal Z^{u,v}_w}_i
   \bigl(\OO_{D_{\mathcal B}},\OO_{\mathcal E}\bigr)=0
 \qquad(i>0).
\]
Hence the displayed Cartier-divisor sequence remains exact on
the left after pullback to both $\mathcal B$ and
$D_{\mathcal B}$.
It follows that a local equation $t$ of $E_{\mathcal B}$ is
a nonzerodivisor on both $\OO_{\mathcal B}$ and
$\OO_{D_{\mathcal B}}$.
In particular, $E_{\mathcal B}$ is an effective Cartier divisor
and
\[
 \OO_{\mathcal B}(-E_{\mathcal B})
 \simeq
 a^*\OO_{\mathcal Z^{u,v}_w}(-\mathcal E).
\]
Locally put $J=\I_{D_{\mathcal B}}$.
Since multiplication by $t$ is injective on
$\OO_{\mathcal B}/J$, one has
\[
 J\cap(t)=tJ.
\]
Indeed, if $tf\in J$, then $t\overline f=0$ in
$\OO_{\mathcal B}/J$, so $\overline f=0$ and $f\in J$.
Therefore the ideal of the scheme-theoretic union
$F(g)=D_{\mathcal B}\cup E_{\mathcal B}$ is
\[
 \begin{aligned}
 \I_{F(g)}
   &=\I_{D_{\mathcal B}}\cap\I_{E_{\mathcal B}}\\
   &\simeq
     \I_{D_{\mathcal B}}
       \otimes\OO_{\mathcal B}(-E_{\mathcal B})\\
   &\simeq
     \mathbf Lp^*\I_D
       \derivedtensor
       a^*\OO_{\mathcal Z^{u,v}_w}(-\mathcal E).
 \end{aligned}
\]
The last tensor product is concentrated in degree zero because
its second factor is a line bundle.
This proves \eqref{eq:ordinary-ideal-pullback}.

If a boundary is empty, its structure sheaf is zero and its
ideal is the ambient structure sheaf; the same conclusions hold.
\end{proof}
Define coherent sheaves on $X^3$ by
\[
 \mathcal S_g=
 \OO_{g_1X^u}\boxtimes\OO_{g_2X^v}\boxtimes\OO_{X_w},\qquad
 \mathcal K_g=
 \OO_{g_1X^u}\boxtimes\OO_{g_2X^v}\boxtimes\xi_w.
\]
\begin{theorem}
\label{prop:ordinary-euler-ideal}
For general $g\in B^2$ the projection $p:\mathcal B^{u,v}_w(g)\to M$
satisfies the ordinary sheaf identities
\begin{equation}\label{eq:ordinary-structure-pushforward}
 p_*\OO_{\mathcal B}\simeq e^*\mathcal S_g,
 \qquad R^ip_*\OO_{\mathcal B}=0\quad(i>0),
\end{equation}
and
\begin{equation}\label{eq:ordinary-specialized-projection}
 p_*\I_{F(g)}\simeq\I_D\otimes e^*\mathcal K_g,
 \qquad R^ip_*\I_{F(g)}=0\quad(i>0).
\end{equation}
In particular,
\begin{equation}\label{eq:ordinary-euler-ideal}
 N^{w,d}_{u,v}=\chi\bigl(\mathcal B^{u,v}_w(g),\I_{F(g)}\bigr).
\end{equation}
\end{theorem}

\begin{proof}
Lemma~\ref{lem:BS} and the exterior-product formula give
\[
 \mathbf R(\tau_g)_*\OO_{\mathcal Z^{u,v}_w}=\mathcal S_g,
 \qquad
 \mathbf R(\tau_g)_*\OO_{\mathcal Z^{u,v}_w}(-\mathcal E)
       =\mathcal K_g.
\]
The square \eqref{eq:ordinary-incidence-definition} is
Tor independent by Lemma~\ref{lem:generic-Tor-independence}.
Tor-independent base change and the projection formula
\cite[Tags~08IB and~08EU]{Stacks2026}, together with
\eqref{eq:ordinary-ideal-pullback}, yield
\begin{equation}\label{eq:ordinary-derived-pushforwards}
 \mathbf Rp_*\OO_{\mathcal B}=\mathbf Le^*\mathcal S_g,
 \qquad
 \mathbf Rp_*\I_{F(g)}
       =\I_D\derivedtensor\mathbf Le^*\mathcal K_g.
\end{equation}
The projection formula in Tag~08EU applies to arbitrary
quasi-coherent derived complexes; no local freeness of
$\I_D$ is required.
Each left side has no negative cohomology, and each right side
has no positive cohomology. Hence both are concentrated in
degree zero. Their zeroth cohomology gives exactly
\eqref{eq:ordinary-structure-pushforward} and
\eqref{eq:ordinary-specialized-projection}, including the
higher-direct-image vanishing.

For the Euler identity, forget equivariance in
\eqref{eq:equivEuler} and write the product of the three
pullbacks as $\mathbf Le^*\mathcal K_1$:
\begin{equation}\label{eq:ordinary-euler-before-moving}
 N^{w,d}_{u,v}
 =\chi\bigl(M,\I_D\derivedtensor\mathbf Le^*\mathcal K_1\bigr).
\end{equation}
The $B$-stable Schubert structure sheaves form a basis of $K(X)$;
therefore $B$ acts trivially on $K(X)$ and $B^2$ acts trivially
on the first two factors of $K(X^3)$. Thus
\begin{equation}\label{eq:ordinary-translation-class}
 [\mathcal K_g]=[\mathcal K_1]\quad\text{in }K(X^3).
\end{equation}
Since $X^3$ is smooth, these classes are perfect and may be
pulled back and tensored with $\I_D$ in $K_0(M)$.
Substitute \eqref{eq:ordinary-translation-class} into
\eqref{eq:ordinary-euler-before-moving} and then use
\eqref{eq:ordinary-derived-pushforwards} and Leray spectral sequence.
\end{proof}

\begin{corollary}[Forgetting the Bott--Samelson factors]
\label{cor:ordinary-unresolved-incidence}
For general $g\in B^2$, define
\[
 \overline F(g)=
 \bigl((M_w^{u,v}(g)\cap D)\cup
       (M_w^{u,v}(g)\cap\ev_3^{-1}(\partial X_w))\bigr)_{\mathrm{red}}.
\]
The factorization $p:\mathcal B^{u,v}_w(g)\to M_w^{u,v}(g)$ satisfies
\begin{align*}
 p_*\OO_{\mathcal B}&\simeq\OO_{M_w^{u,v}(g)},&
 R^ip_*\OO_{\mathcal B}&=0\quad(i>0),\\
 p_*\I_{F(g)}&\simeq\I_{\overline F(g)/M_w^{u,v}(g)},&
 R^ip_*\I_{F(g)}&=0\quad(i>0).
\end{align*}
The scheme $M_w^{u,v}(g)$ is normal and has rational singularities.
Furthermore,
\[
 H^i\bigl(\mathcal B^{u,v}_w(g),\I_{F(g)}\bigr)
 \simeq H^i\bigl(M_w^{u,v}(g),
                  \I_{\overline F(g)/M_w^{u,v}(g)}\bigr)
 \qquad(i\geq0).
\]
\end{corollary}
\begin{proof}
The variety $M\times_{X,\ev_3}X_w$ has rational singularities:
$\ev_3$ is locally trivial by
Lemma~\ref{lem:equivariant-local-triviality}, its fibers have
rational singularities by \cite[Lemma~3]{Brion2002}, and
$X_w$ has rational singularities.
The relative Kleiman--Bertini theorem for rational singularities
\cite[Theorem~2.5]{BuchChaputMihalceaPerrin2013},
which follows from Brion's lemma, applied to
\[
 M\times_X X_w\longrightarrow X^2
 \longleftarrow X^{u,v},
\]
therefore gives rational singularities for general
$G^2$-translates.
Since $X^{u,v}$ is $(B^-)^2$-stable and $BB^-$ is dense in $G$,
the same holds for $M_w^{u,v}(g)$ for general $g\in B^2$.
In particular, $M_w^{u,v}(g)$ is normal.
Let $j:M_w^{u,v}(g)\hookrightarrow M$ be the inclusion.
Since $e^*\mathcal S_g=j_*\OO_{M_w^{u,v}(g)}$ and $j_*$
is exact and faithful,
Theorem~\ref{prop:ordinary-euler-ideal} gives
\[
 p_*\OO_{\mathcal B}
   \simeq\OO_{M_w^{u,v}(g)},
 \qquad
 R^ip_*\I_{F(g)}=0\quad(i>0).
\]
Moreover, $F(g)$ is reduced and its image is $\overline F(g)$.
Under the structure-sheaf identification, a function vanishes
on $\overline F(g)$ exactly when its pullback vanishes on $F(g)$.
Thus

\[
 p_*\I_{F(g)}
   \simeq\I_{\overline F(g)/M_w^{u,v}(g)}.
\]
The cohomology isomorphisms follow from Leray spectral sequence.
\end{proof}


\section{Nonequivariant positivity}
\label{sec:ordinary-positivity}
In this section we prove the non-equivariant version of the positivity
of the QK Schubert structure constants.
For general $g\in B^2$, recall the schemes $\mathcal B=\mathcal B^{u,v}_w(g)$ and
$M_w^{u,v}(g)$, their reduced boundaries $F=F(g)$ and
$\overline F=\overline F(g)$, and the maps $p:\mathcal B\to M$ and
$a_3:\mathcal B\to Z_w$ from the preceding section. Recall the
very ample line bundle $H$ on $X$ and the Cartier divisor
$\Delta_H$ on $M$ from \cref{sec:big}. By \cref{lem:semiample},
$(\Delta_H)_{\mathrm{red}}=D$.

\subsection{A nef and big divisor with the required support}
Choose an effective Bott--Samelson boundary divisor
\begin{equation}\label{eq:ordinary-bs-polarization}
 A_E=\sum_i b_iE_{3,i},\qquad b_i\in\Z_{>0},
\end{equation}
such that both $A_E$ and $A_E-\tau_3^*H$ are ample on $Z_w$.
This is possible by taking a sufficiently large positive multiple
of the ample boundary divisor in \cref{lem:BS}. If $Z_w$ is a
point, take $A_E=0$; we use the usual conventions for ampleness
and bigness on a point.

\begin{proposition}
\label{prop:ordinary-boundary-polarization}
If $\mathcal B$ is nonempty, the divisor
\begin{equation}\label{eq:ordinary-polarization-divisor}
 A=p^*\Delta_H+a_3^*A_E
\end{equation}
is effective and Cartier, with reduced support $F$. It is semiample
and restricts to a nef and big divisor on each irreducible component
of $\mathcal B$.
\end{proposition}

\begin{proof}
By \cref{prop:ordinary-incidence-geometry}, no component of
$\mathcal B$ maps into either boundary. Thus both pullbacks
are effective Cartier divisors, with reduced supports
$D_{\mathcal B}$ and $E_{\mathcal B}$, respectively.

Consider the projective variety $R_H$ and the ample line bundle
$L_H$ on it given by
\[
 R_H=Q_{m_H}\times Z_w,\qquad
 L_H=\OO_{Q_{m_H}}(1)\boxtimes
       \bigl(\OO_{Z_w}(A_E)\otimes\tau_3^*(H^\vee)\bigr).
\]
For $\theta=(\Phi\circ p,a_3):\mathcal B\to R_H$ we have
\begin{equation}\label{eq:ordinary-polarization-decomposition}
 \OO_{\mathcal B}(A)\simeq\theta^*L_H.
\end{equation}
Indeed, \eqref{eq:quasimap-pullback} gives
$\Phi^*\OO_{Q_{m_H}}(1)\simeq\OO_M(\Delta_H)\otimes\ev_3^*H$,
and the two factors involving $H$ cancel since
$\ev_3\circ p=\tau_3\circ a_3$. This proves semiampleness.

Let $C$ be an irreducible component of $\mathcal B$.
By \cref{prop:ordinary-incidence-geometry}, $p|_C$ is birational
onto its image and $p(C)$ meets $U$. Since $\Phi|_U$ is injective,
$\Phi\circ p$ and hence $\theta$ are generically finite onto their
images on $C$. The pullback of $L_H$ to $C$ is therefore nef and
big by the projection formula, as in \cref{lem:big}.
\end{proof}

\begin{remark}
The multiplicities in \eqref{eq:ordinary-polarization-divisor}
enter only in the construction of a nef and big divisor.
The sheaf in \eqref{eq:ordinary-euler-ideal} is still the ideal
$\I_F$ of the reduced boundary.
\end{remark}

\subsection{Proof of nonequivariant positivity}

\begin{theorem}[Nonequivariant QK positivity]
\label{thm:ordinary-positivity}
Let $d$ be effective and $u,v,w\in W^P$, and put
$r=\ell(w)+\deg(q^d)-\ell(u)-\ell(v)$.
For general $g\in B^2$, let
\[
 M_w^{u,v}(g)=\ev_1^{-1}(g_1X^u)\cap\ev_2^{-1}(g_2X^v)
                \cap\ev_3^{-1}(X_w)
\]
with its scheme-theoretic intersection structure, and set
\[
 \overline F=\overline F(g)=
 \bigl((M_w^{u,v}(g)\cap D)\cup
 (M_w^{u,v}(g)\cap\ev_3^{-1}(\partial X_w))\bigr)_{\mathrm{red}}.
\]
If $r<0$, then $M_w^{u,v}(g)$ is empty and $N^{w,d}_{u,v}=0$.
If $r\geq0$, then
\begin{equation}\label{eq:ordinary-unresolved-top-cohomology}
\begin{aligned}
 H^i\bigl(M_w^{u,v}(g),\I_{\overline F/M_w^{u,v}(g)}\bigr)&=0
                    &&(i\geq0,\ i\ne r),\\
 (-1)^rN^{w,d}_{u,v}
 &=\dim_{\C}H^r\bigl(M_w^{u,v}(g),\I_{\overline F/M_w^{u,v}(g)}\bigr)
 \geq0.
\end{aligned}
\end{equation}
For an empty incidence all cohomology groups are zero.
\end{theorem}

\begin{proof}
If $r<0$, \cref{prop:ordinary-incidence-geometry} gives
$\mathcal B=\varnothing$. Since $p:\mathcal B\to M_w^{u,v}(g)$ is surjective, $M_w^{u,v}(g)$ is
also empty, and \cref{prop:ordinary-euler-ideal} gives
$N^{w,d}_{u,v}=0$. The assertions are likewise immediate when
$r\geq0$ and $\mathcal B$ is empty.

Suppose $\mathcal B$ is nonempty. Its normal irreducible components are
disjoint and have dimension $r$. For $r>0$,
\cref{rem:incidence-klt-lc,prop:ordinary-boundary-polarization}
verify all hypotheses of \cref{lem:mixed-boundary-vanishing}
on each component. Applying that proposition gives
$H^i(\mathcal B,\I_F)=0$ for $i<r$; cohomology above degree $r$
vanishes by dimension. For $r=0$, $\mathcal B$ is a finite reduced
scheme and $F$ is empty, so the same concentration holds.
Taking Euler characteristics in \eqref{eq:ordinary-euler-ideal}
therefore gives
\begin{equation}\label{eq:ordinary-top-cohomology}
\begin{aligned}
 H^i(\mathcal B,\I_F)&=0 &&(i\geq0,\ i\ne r),\\
 (-1)^rN^{w,d}_{u,v}&=\dim_{\C}H^r(\mathcal B,\I_F)\geq0.
\end{aligned}
\end{equation}
Finally, \cref{cor:ordinary-unresolved-incidence} identifies
these cohomology groups with
$H^i(M_w^{u,v}(g),\I_{\overline F/M_w^{u,v}(g)})$, proving
\eqref{eq:ordinary-unresolved-top-cohomology}.
\end{proof}

This completes the nonequivariant proof. Next we focus on the equivariant statement, which requires us to
introduce mixing spaces. The additional ingredients are the base boundary,
the base twists required for global positivity, and the final
polynomiality argument.


\section{Equivariant quantum \texorpdfstring{$K$}{K}-theory via mixing spaces}
\label{sec:coeff}
We now turn to the proof of the equivariant version of the positivity theorem. To this aim, we use the approach of Anderson, Griffeth and Miller
\cite{AndersonGriffethMiller2011} who proved the similar non-quantum positivity in $K_T(X)$. In particular, we construct the mixing spaces of
all the objects used in the non-equivariant proof, and then we need to ensure
that the mixing space analogue of the Kawamata-Viehweg vanishing holds.

\subsection{Mixing spaces and transversality}
Let $t_i=e^{-\alpha_i}$ and $h_i=1-t_i$ and recall the adjoint torus
$T_{\mathrm{ad}}$ from
\eqref{eq:rootring} above. Choose $m\ge0$ and the
principal $T_{\mathrm{ad}}$-bundle
\[
 E_m=(\C^{m+1}\setminus\{0\})^s
 \longrightarrow P_m=(\PP^m)^s
\]
with the convention that the character $e^{\alpha_i}$ gives
$\OO_i(1)$. For a $T_{\mathrm{ad}}$-scheme $V$ write
$\mathcal V=E_m\times^{T_{\mathrm{ad}}}V$.
This is a Zariski locally trivial fibration over
$P_m$. Characters map to
\[
 t_i\longmapsto[\OO_i(-1)],\qquad
 h_i\longmapsto1-[\OO_i(-1)].
\]
In particular,
$K(P_m)=\Z[h_1,\ldots,h_s]/(h_1^{m+1},\ldots,h_s^{m+1})$.
Write the formal expansion of the structure constant
$N^{w,d}_{u,v}(T)\in R(T_{\mathrm{ad}})$ at $t_1=\cdots=t_s=1$ as
\begin{equation}\label{eq:formalcoeff}
 N^{w,d}_{u,v}(T)=\sum_{J\in\N^s}a_Jh^J .
\end{equation}
Each $a_J$ is well defined without assuming that this series is finite.
For $J=(j_1,\ldots,j_s)$ with $j_i\le m$, choose
\[
 P_J=\prod_i\PP^{j_i}\subset P_m,\qquad |J|=\sum_i j_i,
\]
and let $\partial P_J$ be the union of one coordinate hyperplane in each
factor with $j_i>0$. A zero-dimensional factor contributes no boundary.
Let $\varphi_m:R(T_{\mathrm{ad}})\to K(P_m)$
be the homomorphism induced by the principal bundle
$E_m\to P_m$, sending a representation $V$ to the class
of the associated vector bundle. Set
\[
 \mathcal N_m:=\varphi_m(N^{w,d}_{u,v}(T))
 =\sum_{0\le j_1,\ldots,j_s\le m}a_Jh^J.
\]
Then, as in Anderson, Griffeth and Miller~\cite[Lemmas~3.4 and 3.6]{AndersonGriffethMiller2011},
\begin{equation}\label{eq:extract}
 a_J=\chi\!\left(P_J,\,
       \mathcal N_m|_{P_J}\otimes\OO_{P_J}(-\partial P_J)\right).
\end{equation}
A subscript $J$ denotes restriction of an associated scheme to
$P_J$. For a bounded equivariant coherent complex on a projective
scheme $V$, the cohomology sheaves of the derived pushforward of
its associated complex to $P_J$ are the bundles associated to its
hypercohomology representations. This follows by trivializing
$E_J=E_m|_{P_J}$ and gluing by the torus action.
Thus \eqref{eq:extract} and \eqref{eq:equivEuler} express $a_J$
as an ordinary Euler characteristic on $\mathcal M_J$.

The associated triple Bott--Samelson space is
\[
 \mathcal Z^{u,v}_{w,J}
 =E_J\times^{T_{\mathrm{ad}}}\mathcal Z^{u,v}_w
 =\mathcal Z^u_J\times_{P_J}\mathcal Z^v_J
                       \times_{P_J}\mathcal Z_{w,J}.
\]
The actions factor through the adjoint torus as explained in
\cref{subsec:metric}. We use the notation
\[
 \mathcal X_J^{(k)}=
 \underbrace{\mathcal X_J\times_{P_J}\cdots
                         \times_{P_J}\mathcal X_J}_{k\text{ factors}},
 \qquad
 e_J=(\ev_1,\ev_2,\ev_3):\mathcal M_J\longrightarrow
                                      \mathcal X_J^{(3)}.
\]
Let the torus act on the Borel subgroup $B$ by conjugation, and define
the group bundle
\[
 \mathscr B=E_m\times^{T_{\mathrm{ad}}}B\longrightarrow P_m,
 \qquad
 \Gamma_0=H^0(P_m,\mathscr B),\qquad \Gamma=\Gamma_0^2.
\]
The two factors of $\Gamma$ act componentwise on the first two
factors of $\mathcal X_J^{(3)}$, fixing the third factor and the base.
Put $\mathcal Z^{u,v}_J=\mathcal Z^u_J\times_{P_J}\mathcal Z^v_J$.
For $z_1,z_2$ over $s\in P_J$, define
\begin{equation}\label{eq:mixed-smooth-action}
 \begin{aligned}
 A_{12}:\Gamma\times\mathcal Z^{u,v}_J&\longrightarrow\mathcal X_J^{(2)},\\
 (\gamma,z_1,z_2)&\longmapsto
   \bigl(\gamma_1(s)\tau_1(z_1),\gamma_2(s)\tau_2(z_2)\bigr).
 \end{aligned}
\end{equation}

\begin{lemma}\label{lemma:A12smooth}
The group $\Gamma_0$ is a connected linear algebraic group.
Relative evaluation
\[
 \epsilon:\Gamma\times P_J\longrightarrow
 \mathscr B|_{P_J}\times_{P_J}\mathscr B|_{P_J},\qquad
 (\gamma,s)\longmapsto\bigl(\gamma_1(s),\gamma_2(s)\bigr)
\]
is smooth and surjective. The map $A_{12}$ is smooth, also when
either or both Bott--Samelson factors are restricted to intersections
of standard boundary components or to their open strata.
These assertions persist after base change to any stratum of
$\partial P_J$.
\end{lemma}
\begin{proof}
We adapt the proof of \cite[Proposition~9.2]{AndersonGriffethMiller2011}
over the fixed base $P_J$. As in \cite[Lemma~6.1]{AndersonGriffethMiller2011},
ordered root subgroup coordinates identify
\[ \Gamma_0 \simeq T\times H^0(P_m,\mathcal W) \]
as varieties,
where $\mathcal W=\bigoplus_{\beta>0}\mathcal L_\beta$ and
$\mathcal L_\beta=\bigotimes_i\OO_i(n_i)$ for
$\beta=\sum_i n_i\alpha_i$. In particular $\Gamma_0$ is affine.
Evaluation is the identity on $T$ times the vector bundle map
\[
 H^0(P_m,\mathcal W)\otimes\OO_{P_m}\longrightarrow\mathcal W.
\]
Since all $n_i\geq0$, this map is locally a projection. Taking two
copies over $P_J$ gives the smooth surjection $\epsilon$.

On a trivializing open set $S\subset P_J$, write
$\epsilon_S:\Gamma\times S\to B^2\times S$ for evaluation.
Then $A_{12}$ is the composite of $\epsilon_S\times\mathrm{id}_{Z^{u,v}}$
and $(g,s,z)\mapsto(s,\alpha(g,z))$, with $\alpha$ as in
\eqref{eq:ordinary-smooth-action}. Both maps are smooth, the first
by base change and the second by \cref{lemma:a-smooth}, also on
the indicated Bott--Samelson strata. Restriction to a base stratum
is again a base change.
\end{proof}
For $\gamma=(\gamma_1,\gamma_2)\in\Gamma$, define
\[
 \tau_\gamma:\mathcal Z^{u,v}_{w,J}\longrightarrow
                                  \mathcal X_J^{(3)},\qquad
 (z_1,z_2,z_3)\longmapsto
 (\gamma_1\tau_1(z_1),\gamma_2\tau_2(z_2),\tau_3(z_3)).
\]
The resolved incidence is the single fiber product
\begin{equation}\label{eq:mixed-incidence-definition}
\begin{tikzcd}[column sep=large,row sep=large]
 \mathcal B^{u,v}_{w,J}(\gamma)
       \arrow[r,"a"]\arrow[d,"p"']
   &\mathcal Z^{u,v}_{w,J}\arrow[d,"\tau_\gamma"]\\
 \mathcal M_J\arrow[r,"e_J"']&\mathcal X_J^{(3)}.
\end{tikzcd}
\end{equation}
Write $a_3$ for its third Bott--Samelson projection and $\pi$ for
its morphism to $P_J$.  Its unresolved incidence is
\[
 M_{w,J}^{u,v}(\gamma)=
 \ev_1^{-1}(\gamma_1\mathcal X^u_J)\cap
 \ev_2^{-1}(\gamma_2\mathcal X^v_J)\cap
 \ev_3^{-1}(\mathcal X_{w,J})\subseteq\mathcal M_J,
\]
with scheme-theoretic intersection structure.  The map $p$ factors
through this incidence and is surjective, since the three
Bott--Samelson maps are surjective.

Let $\mathcal E_{3,J}\subset\mathcal Z_{w,J}$ be the associated
full reduced boundary, and put
\[
 \mathcal E_J=
 \mathcal Z^u_J\times_{P_J}\mathcal Z^v_J
                  \times_{P_J}\mathcal E_{3,J}
       \subseteq\mathcal Z^{u,v}_{w,J}.
\]
For a fixed parameter, abbreviate the resolved incidence by
$\mathcal B=\mathcal B^{u,v}_{w,J}(\gamma)$. Let $\mathcal D_J=E_J\times^{T_{\mathrm{ad}}}D
\subset\mathcal M_J$ be the mixing space associated
to the boundary $D\subset M$ associated to the marking $3$.
Set
\[
 D_{\mathcal B}=\mathcal B\times_{\mathcal M_J}\mathcal D_J,
 \qquad E_{\mathcal B}=a^{-1}(\mathcal E_J)
                         =a_3^{-1}(\mathcal E_{3,J}),
 \qquad H_{\mathcal B}=\pi^{-1}(\partial P_J).
\]
The inverse images and
$F_J(\gamma)=D_{\mathcal B}\cup E_{\mathcal B}\cup H_{\mathcal B}$
are initially scheme-theoretic.  The following proposition proves
that these boundaries are reduced for a general parameter.

\begin{proposition}\label{prop:mixed-incidence-geometry}
There is a nonempty Zariski-open subset of $\Gamma$ such that, for
every parameter in that subset, the following assertions hold.
\begin{enumerate}
 \item $\mathcal B^{u,v}_{w,J}(\gamma)$ is empty, or is normal and
 projective of pure dimension $r+|J|$, with finite quotient
 singularities.
 \item $D_{\mathcal B}$, $E_{\mathcal B}$, and $H_{\mathcal B}$
 are reduced divisors, possibly empty, and no two have a common
 irreducible component.  Their union has normal crossings in
 smooth finite quotient charts.  The divisors $E_{\mathcal B}$
 and $H_{\mathcal B}$ are Cartier when nonempty.
 \item Each component meets the inverse image of $U$, the open
 cells of all three Bott--Samelson factors, and the complement of
 $\partial P_J$.  The proper map $p$ is generically one-to-one
 onto its image on every component.
\end{enumerate}
In particular, the incidence is empty if $r+|J|<0$.
\end{proposition}

\begin{proof}
We adapt the proof of \cref{prop:ordinary-incidence-geometry}
at the level of the universal incidence. Let $\mathfrak B\to B^2$
be the family in \eqref{eq:ordinary-universal-factorization}, and set
\[
 \mathfrak I_J=\mathcal M_J\times_{\mathcal X_J^{(3)}}
                  (\Gamma\times\mathcal Z^{u,v}_{w,J}).
\]
Over a trivializing open set $S\subset P_J$ as above, the defining
equations give a Cartesian square
\[
\begin{tikzcd}[column sep=large]
 \mathfrak I_J|_S \arrow[r] \arrow[d] & \mathfrak B\times S \arrow[d]\\
 \Gamma\times S \arrow[r,"\epsilon_S"'] & B^2\times S .
\end{tikzcd}
\]
Indeed, at $(\gamma,s)$ the two translates are given by
$g=(\gamma_1(s),\gamma_2(s))$. The upper arrow is smooth of
relative dimension $\dim\Gamma-\dim B^2$ by the lemma above.
Thus $\mathfrak I_J$ has pure dimension $\dim\Gamma+r+|J|$
when nonempty.

The same square applies to the stable-map and Bott--Samelson
boundaries. Before pulling back, add the product boundary
$\mathfrak B\times(S\cap\partial P_J)$. Smooth base change preserves
the reduced boundary schemes and the normal crossings of their
reduced inverse images on the smooth finite quotient charts used
in the proof of \cref{prop:ordinary-incidence-geometry}.

Now apply generic smoothness over $\Gamma$ to these charts and
all their strata, and generic reducedness to the boundary schemes
downstairs, as in that proof. The general fiber of a codimension-$k$
stratum is empty or has dimension $r+|J|-k$. Thus the boundary
equations for $E_{\mathcal B}$ and $H_{\mathcal B}$ vanish on no
component. On the common open locus $p$ is an isomorphism onto
its image as before. Projectivity follows since the
incidence is closed in the product over $P_J$ of the associated
projective schemes, using linearized ample bundles on the factors
\cite[Theorem~2.14]{Brion2015}.
\end{proof}

\subsection{Tor independence and direct images}
We give next the relative versions of \cref{lem:generic-Tor-independence}
and \cref{prop:ordinary-euler-ideal}.

\begin{lemma}\label{lem:mixed-triple-tor}
For general $\gamma\in\Gamma$, the four fiber products over
$\mathcal X_J^{(3)}$ obtained by taking
\[
 V\in\{\mathcal M_J,\mathcal D_J\},\qquad
 Z'\in\{\mathcal Z^{u,v}_{w,J},\mathcal E_J\}
\]
are Tor independent, with the map from $Z'$ translated by $\gamma$
in the first two factors.  In particular,
\[
 \mathbf Lp^*\mathcal I_{\mathcal D_J/\mathcal M_J}
     \simeq\mathcal I_{D_{\mathcal B}/\mathcal B},
 \qquad
 \mathbf La^*\mathcal O_{\mathcal E_J}
     \simeq\mathcal O_{E_{\mathcal B}}.
\]
The equation of $E_{\mathcal B}$ is a nonzerodivisor on both
$\mathcal O_{\mathcal B}$ and $\mathcal O_{D_{\mathcal B}}$.
\end{lemma}

\begin{proof}
Use the two Cartesian squares in the proof of
\cref{lem:generic-Tor-independence}, taking products over $P_J$.
For $\Sigma_3=\mathcal Z_{w,J}$ or $\mathcal E_{3,J}$ the first
step forms $V_{\Sigma_3}=V\times_{\mathcal X_J,\ev_3}\Sigma_3$.
This square is Tor independent since $\ev_3|_V$ is flat by
\cref{lem:equivariant-local-triviality} in local trivializations.

In the second step the moving map is
\[
 A_{12}\times_{P_J}\mathrm{id}_{\Sigma_3}:
 \Gamma\times(\mathcal Z^{u,v}_J\times_{P_J}\Sigma_3)
 \longrightarrow \mathcal X_J^{(2)}\times_{P_J}\Sigma_3 .
\]
It is smooth by base change from \eqref{eq:mixed-smooth-action} and \cref{lemma:A12smooth}.
Apply \cite[Theorem~2.2]{Sierra2009} with parameter space $\Gamma$
and fixed sheaf $\OO_{V_{\Sigma_3}}$ over this target via
$(\ev_1,\ev_2,\mathrm{pr}_{\Sigma_3})$.
This gives Tor independence of the second square for general
$\gamma$. Composing the squares and pulling back the ideal sequences
of $\mathcal D_J$ and $\mathcal E_J$ gives the assertions exactly
as in \cref{lem:generic-Tor-independence}.
\end{proof}

Let $\boldsymbol\xi_{w,J}$ denote the associated sheaf of $\xi_w$
on $\mathcal X_J$, supported on $\mathcal X_{w,J}$.  Exterior
products in the next display are over $P_J$:
\[
 \begin{aligned}
 \mathcal S_\gamma={}&
  \mathcal O_{\gamma_1\mathcal X^u_J}
       \boxtimes_{P_J}\mathcal O_{\gamma_2\mathcal X^v_J}
       \boxtimes_{P_J}\mathcal O_{\mathcal X_{w,J}},\\
 \mathcal K_\gamma={}&
  \mathcal O_{\gamma_1\mathcal X^u_J}
       \boxtimes_{P_J}\mathcal O_{\gamma_2\mathcal X^v_J}
       \boxtimes_{P_J}\boldsymbol\xi_{w,J}.
 \end{aligned}
\]
The Bott--Samelson pushforward identities of Lemma~\ref{lem:BS},
associated over the base, give
\begin{equation}\label{eq:mixed-bs-direct-images}
\begin{aligned}
 (\tau_\gamma)_*\mathcal O_{\mathcal Z^{u,v}_{w,J}}
    &\simeq \mathcal S_\gamma \/, \qquad
 (\tau_\gamma)_*\mathcal O_{\mathcal Z^{u,v}_{w,J}}(-\mathcal E_J)
    \simeq \mathcal K_\gamma,\\
 R^i(\tau_\gamma)_*\mathcal O_{\mathcal Z^{u,v}_{w,J}}
    &=R^i(\tau_\gamma)_*
       \mathcal O_{\mathcal Z^{u,v}_{w,J}}(-\mathcal E_J)
      =0\qquad (i>0).
\end{aligned}
\end{equation}
The identities follow locally
on the base from the exterior-product formula and glue naturally.

\begin{proposition}\label{prop:mixed-euler-ideal}
For general $\gamma\in\Gamma$, with
$\mathcal B=\mathcal B^{u,v}_{w,J}(\gamma)$, one has
\[
 \begin{aligned}
 p_*\mathcal O_{\mathcal B}
    &\simeq e_J^*\mathcal S_\gamma
      =\mathcal O_{M_{w,J}^{u,v}(\gamma)},\\
 p_*\mathcal I_{F_J(\gamma)/\mathcal B}
    &\simeq\mathcal I_{\mathcal D_J/\mathcal M_J}
       \otimes e_J^*\mathcal K_\gamma
       \otimes s_M^*\mathcal O_{P_J}(-\partial P_J),\\
 R^ip_*\mathcal O_{\mathcal B}
    &=R^ip_*\mathcal I_{F_J(\gamma)/\mathcal B}=0
       \qquad(i>0).
 \end{aligned}
\]
Here $s_M:\mathcal M_J\to P_J$ is the base projection and
sheaves on the unresolved incidence are viewed as sheaves on
$\mathcal M_J$.  In particular,
\begin{equation}\label{eq:mixed-euler-ideal}
 a_J=\chi\bigl(\mathcal B^{u,v}_{w,J}(\gamma),
                         \mathcal I_{F_J(\gamma)}\bigr).
\end{equation}
\end{proposition}

\begin{proof}
The new boundary is $H_{\mathcal B}=\pi^*\partial P_J$.
By \cref{prop:mixed-incidence-geometry}, its local equation is a
nonzerodivisor on the reduced union $D_{\mathcal B}\cup E_{\mathcal B}$.
Thus adjoining $H_{\mathcal B}$ tensors the ideal of that union
by $\OO_{\mathcal B}(-H_{\mathcal B})$. Using
\cref{lem:mixed-triple-tor} as in \eqref{eq:ordinary-ideal-pullback}
gives
\[
 \I_{F_J(\gamma)}\simeq
 \Lpull p^*\I_{\mathcal D_J/\mathcal M_J}
 \otimes a^*\OO_{\mathcal Z^{u,v}_{w,J}}(-\mathcal E_J)
 \otimes\pi^*\OO_{P_J}(-\partial P_J).
\]
We may now repeat the proof of \cref{prop:ordinary-euler-ideal}
using \eqref{eq:mixed-bs-direct-images} and $\pi=s_M\circ p$.
Tor-independent base change and the projection formula give
\begin{align*}
 \R p_*\OO_{\mathcal B}
    &\simeq\Lpull e_J^*\mathcal S_\gamma,\\
 \R p_*\I_{F_J(\gamma)}
    &\simeq\I_{\mathcal D_J/\mathcal M_J}
       \derivedtensor\Lpull e_J^*\mathcal K_\gamma
       \otimes s_M^*\OO_{P_J}(-\partial P_J).
\end{align*}
As in \eqref{eq:ordinary-derived-pushforwards}, the left sides
have no negative cohomology and the right sides have no positive
cohomology. Taking degree zero proves the direct-image assertions.

By \eqref{eq:extract} and \eqref{eq:equivEuler},
\begin{equation}\label{eq:mixed-euler-before-moving}
 a_J=\chi\!\left(\mathcal M_J,\,
  \I_{\mathcal D_J/\mathcal M_J}
  \derivedtensor\Lpull e_J^*\mathcal K_1
  \otimes s_M^*\OO_{P_J}(-\partial P_J)\right).
\end{equation}
To move the first two conditions, put $Y=\mathcal X_J^{(3)}$.
As a variety $\Gamma$ is a product of a torus and an affine space,
hence is open in an affine space. Homotopy invariance and localization
therefore make $K_0(Y)\to K_0(\Gamma\times Y)$ surjective.
Restriction to each $\{\gamma\}\times Y$ is a left inverse, so all
these restrictions coincide. Applying this to the pullback of
$\mathcal K_1$ by $(\gamma,y)\mapsto\gamma^{-1}y$ gives
\begin{equation}\label{eq:mixed-translation-class}
 [\mathcal K_\gamma]=[\mathcal K_1]\qquad\text{in }K_0(Y).
\end{equation}
Since $Y$ is smooth, these classes are perfect. We may therefore
substitute $\mathcal K_\gamma$ for $\mathcal K_1$ in
\eqref{eq:mixed-euler-before-moving}. The second direct-image
identity and the Leray spectral sequence give \eqref{eq:mixed-euler-ideal}.
\end{proof}


\section{The divisor on the mixing space and the vanishing theorem}
\label{sec:mixed-polarization}
In this section we introduce and study the mixing space
analogue of the divisor from \cref{sec:big}.
We apply the construction of \cref{prop:ordinary-boundary-polarization}
over $P_J$. For general $\gamma\in\Gamma$, suppose that
$\mathcal B=\mathcal B^{u,v}_{w,J}(\gamma)$ is nonempty, and write
$F=F_J(\gamma)$. Let
\[
 p:\mathcal B\to\mathcal M_J,\qquad
 a_3:\mathcal B\to\mathcal Z_{w,J},\qquad
 \pi:\mathcal B\to P_J
\]
be the projections. The third incidence condition is fixed, so
\begin{equation}\label{eq:mixed-third-fixed}
 \ev_3\circ p=\tau_3\circ a_3.
\end{equation}
Recall from \cref{prop:mixed-incidence-geometry} that
\begin{equation}\label{eq:mixed-reduced-boundary}
 F=(p^{-1}\mathcal D_J)_{\mathrm{red}}
 \cup(a_3^{-1}\mathcal E_{3,J})_{\mathrm{red}}
 \cup(\pi^{-1}\partial P_J)_{\mathrm{red}}.
\end{equation}

Choose $H$ with a $G$-linearization as in \cref{sec:big}.
Let $\Delta_{H,J}$ and $\mathcal A_E$ be the effective Cartier
divisors on $\mathcal M_J$ and $\mathcal Z_{w,J}$ associated to
the $T$-invariant divisors $\Delta_H$ and $A_E$, respectively.
On local trivializations of the principal $T$-bundle
$E_J=E_m|_{P_J}$, these are products with the corresponding
divisors on the fibers. In particular,
$(\Delta_{H,J})_{\mathrm{red}}=\mathcal D_J$.

The $T$-equivariant morphism $\Phi$ induces a morphism over $P_J$
\[
 \Phi_J:\mathcal M_J\longrightarrow
 \mathcal Q_J:=E_J\times^T Q_{m_H}.
\]
Here $m_H=\langle c_1(H),d\rangle$ is independent of the integer
$m$ used to approximate the classifying space. Since $\Phi_J$ is a morphism over
$P_J$ and restricts to $\Phi$ on each fiber in a local
trivialization, it is injective on $\mathcal U_J$.

\begin{proposition}\label{prop:mixed-boundary-polarization}
For every sufficiently large positive integer $K$, the divisor
\begin{equation}\label{eq:mixed-polarization-divisor}
 A_J=p^*\Delta_{H,J}+a_3^*\mathcal A_E+K\pi^*\partial P_J
\end{equation}
is effective and Cartier, with reduced support $F$. Its restriction
to each irreducible component of $\mathcal B$ is nef and big.
\end{proposition}

\begin{proof}
By \cref{prop:mixed-incidence-geometry}, no component of
$\mathcal B$ maps into any of the three boundary supports.
The pullbacks in \eqref{eq:mixed-polarization-divisor} are
therefore effective Cartier divisors. For $K>0$ their weighted sum has
reduced support $F$ by \eqref{eq:mixed-reduced-boundary}.

Recall the variety $R_H=Q_{m_H}\times Z_w$ and the ample line
bundle $L_H$ from the proof of
\cref{prop:ordinary-boundary-polarization}. Give $L_H$ the
$T$-linearization induced by $H$, the tautological bundle on
$Q_{m_H}$ and the invariant divisor $A_E$. Write
\[
 s:\mathcal R_J=E_J\times^T R_H
    =\mathcal Q_J\times_{P_J}\mathcal Z_{w,J}\longrightarrow P_J
\]
for the projection and $\mathcal L_{H,J}$ for the line bundle
associated to $L_H$. The line bundle $\mathcal L_{H,J}$ is
relatively ample over $P_J$, as is seen on local trivializations.
The bundle $\OO_{P_J}(\partial P_J)$ is the exterior product of
the hyperplane bundles on the positive-dimensional factors, hence
is ample. If $P_J$ is a point, it is the trivial bundle, also ample.
It follows from \cite[Tag~0892]{Stacks2026} that
\[
 \mathcal L_{H,J}\otimes s^*\OO_{P_J}(K\partial P_J)
\]
is ample on $\mathcal R_J$ for all sufficiently large integers $K$.

Set $\theta_J=(\Phi_J\circ p,a_3):\mathcal B\to\mathcal R_J$.
The equivariant isomorphism \eqref{eq:quasimap-pullback} descends
to the mixing spaces. By \eqref{eq:mixed-third-fixed}, the two
pullbacks of the line bundle associated to $H$ cancel as in
\eqref{eq:ordinary-polarization-decomposition}. Since
$s\circ\theta_J=\pi$, we obtain
\begin{equation}\label{eq:mixed-polarization-decomposition}
 \OO_{\mathcal B}(A_J)\simeq
 \theta_J^*\bigl(\mathcal L_{H,J}\otimes
             s^*\OO_{P_J}(K\partial P_J)\bigr).
\end{equation}
For each irreducible component $C$ of $\mathcal B$, the map
$p|_C$ is generically finite onto its image and $p(C)$ meets
$\mathcal U_J$ by \cref{prop:mixed-incidence-geometry}.
It follows from the injectivity of $\Phi_J$ on $\mathcal U_J$
that $\theta_J|_C$ is generically finite onto its image. The
pullback in \eqref{eq:mixed-polarization-decomposition} is thus
nef and big on $C$, whether or not $C$ dominates $P_J$.
\end{proof}

\begin{remark}
Increasing $K$ changes only the auxiliary divisor. The reduced
boundary $F$, its ideal sheaf and the Euler characteristic in
\eqref{eq:mixed-euler-ideal} are independent of $K$.
\end{remark}

We are now ready to prove the main result of this section.
\begin{corollary}\label{cor:mixed-incidence-vanishing}
For general $\gamma\in\Gamma$, assume that
$\mathcal B=\mathcal B^{u,v}_{w,J}(\gamma)$ is nonempty,
and let $F=F_J(\gamma)$ be its reduced boundary.
Then
\[
 H^i(\mathcal B,\mathcal O_{\mathcal B}(-F))=0
 \qquad\text{for }i\ne r+|J|.
\]
In particular,
\[
 \chi(\mathcal B,\mathcal O_{\mathcal B}(-F))
 =(-1)^{r+|J|}
 \dim_{\C}H^{r+|J|}(\mathcal B,\mathcal O_{\mathcal B}(-F)).
\]
\end{corollary}

\begin{proof}
By \cref{prop:mixed-incidence-geometry}, $\mathcal B$ is normal
and projective of pure dimension $r+|J|$, with finite quotient
singularities, and $F$ has normal crossings in smooth finite
quotient charts. As in the proof of \cref{lem:incidence-klt-lc},
it follows that $\mathcal B$ is klt, $F$ is $\Q$-Cartier,
and the pair $(\mathcal B,F)$ is log canonical.
By \cref{prop:mixed-boundary-polarization}, $F$ supports a nef
and big $\Q$-Cartier divisor on each irreducible component
of $\mathcal B$. The assertion follows from
\cref{cor:mixed-top-cohomology}.
\end{proof}


\section{Proof of equivariant positivity}
\label{sec:finish}
From definition, the structure constant $N^{w,d}_{u,v}(T)$
is a Laurent polynomial in the variables $t_i=e^{-\alpha_i}$.
However, \Cref{thm:main} states that it is a {\em polynomial}
in $t_i-1$ with coefficients of predictable sign. Interestingly, the
polynomiality property follows from positivity, as
an elementary property of power series with nonnegative coefficients. We first prove this fact separately, after which we are ready to complete the proof of \cref{thm:main}.

\begin{lemma}\label{lem:polynomial}
Let $f\in\Z[y_1^{\pm1},\ldots,y_s^{\pm1}]$, and write
\[
 f(1+y_1,\ldots,1+y_s)=\sum_{J\in\N^s}b_Jy^J
 \quad\text{in }\Z[[y_1,\ldots,y_s]].
\]
If $b_J\geq 0$ for all $J$, then the series is finite and
$f\in\N[y_1-1,\ldots,y_s-1]$.
\end{lemma}

\begin{remark}
Equivalently, \cref{lem:polynomial} gives the identity
\[
 \Z[t_1^{\pm1},\ldots,t_s^{\pm1}]
 \cap
 \N[[t_1-1,\ldots,t_s-1]]
 =
 \N[t_1-1,\ldots,t_s-1],
\]
where the intersection is taken inside the formal power series
ring $\Z[[t_1-1,\ldots,t_s-1]]$, via the Taylor expansion
at $(1,\ldots,1)$.
\end{remark}

\begin{proof}
Choose $I\in\N^s$ such that $g(y)=y^If(y)$ is a polynomial.
Since $(1+y)^I=\prod_i(1+y_i)^{I_i}$ has nonnegative coefficients
and constant term $1$, we have
\[
 0\leq b_J\leq [y^J]\bigl((1+y)^I f(1+y)\bigr)
             =[y^J]g(1+y).
\]
By the hypothesis on $g$, the right-hand side vanishes for all but finitely many $J$.
\end{proof}

We now restate and prove \cref{thm:main}.

\begin{theorem}[Equivariant quantum $K$-positivity]
\label{thm:equivariant-positivity}
Let $X=G/P$. For $u,v,w\in W^P$ and an effective curve class
$d\in H_2(X,\Z)$, put
\[
  r=\ell(w)+\deg(q^d)-\ell(u)-\ell(v),\qquad
  \deg(q^d)=\int_d c_1(TX).
\]
The Schubert structure constant in \eqref{eq:product} satisfies
the following two properties.
\begin{enumerate}[label=\textup{(\roman*)}]
 \item \emph{Polynomiality.}
 $N^{w,d}_{u,v}(T)\in\Z[e^{-\alpha_1},\ldots,e^{-\alpha_s}]$.
 \item \emph{Sign positivity.}
 $(-1)^r N^{w,d}_{u,v}(T)
 \in\N[e^{-\alpha_1}-1,\ldots,e^{-\alpha_s}-1]$.
\end{enumerate}
\end{theorem}

\begin{proof}
Set $f(t)=(-1)^r N^{w,d}_{u,v}(T)$. Since $y_i=t_i-1=-h_i$,
the expansion \eqref{eq:formalcoeff} gives
\[
 f(1+y)=\sum_{J\in\N^s}b_Jy^J \/.
\]
Fix $J=(j_1,\ldots,j_s)$ and choose $m\geq\max_i j_i$ in the
mixing space construction of Section~\ref{sec:coeff}.
For general $\gamma\in\Gamma$, let
$\mathcal B=\mathcal B^{u,v}_{w,J}(\gamma)$ and $F=F_J(\gamma)$.
By \eqref{eq:mixed-euler-ideal},
\[
 (-1)^{r+|J|}b_J=\chi(\mathcal B,\I_F).
\]
If $\mathcal B$ is empty, then $b_J=0$. Otherwise,
$\dim\mathcal B=r+|J|$ by \cref{prop:mixed-incidence-geometry}.
Since $\I_F=\OO_{\mathcal B}(-F)$,
\cref{cor:mixed-incidence-vanishing} gives
\begin{equation}\label{eq:cohom}
 b_J=(-1)^{r+|J|}\chi(\mathcal B,\I_F)
    =\dim_{\C}H^{r+|J|}(\mathcal B,\I_F)\geq 0.
\end{equation}

Thus every Taylor coefficient of $f$ at $(1,\ldots,1)$ is
nonnegative. Since $f$ is a Laurent polynomial, \cref{lem:polynomial}
shows that the sum
\[
 (-1)^r N^{w,d}_{u,v}(T)
 =\sum_{J\in\N^s}b_J\prod_{i=1}^s(e^{-\alpha_i}-1)^{j_i}
\]
is in fact finite. This proves \textup{(ii)}, and expanding the products
gives \textup{(i)}.
\end{proof}


\bibliographystyle{halpha}
\bibliography{qkt_biblio}

\end{document}